\documentclass[11pt]{article}

\usepackage[T1]{fontenc}
\usepackage{lmodern}
\usepackage{float}
\usepackage{amsmath, amssymb, amsthm}
\usepackage[margin=2cm]{geometry}
\usepackage{color, graphicx}
\usepackage{multirow}
\usepackage{parskip}
\usepackage{tikz}
\usetikzlibrary{arrows.meta,calc}
\usepackage{subcaption}

\usepackage{etoolbox}
\makeatletter
\patchcmd{\@maketitle}{\LARGE \@title}{\LARGE\bfseries\@title}{}{}

\renewcommand{\@seccntformat}[1]{\csname the#1\endcsname.\quad}
\makeatother

\definecolor{darkblue}{rgb}{0,0,.5}

\usepackage{hyperref}
\hypersetup{
    colorlinks=true,        % false: boxed links; true: colored links
    linkcolor=darkblue,        % color of internal links
    citecolor=darkblue,        % color of links to bibliography
    urlcolor=darkblue         % color of external links
}

\makeatletter
\def\th@plain{%
    \thm@notefont{}% same as heading font
    \itshape % body font
}
\def\th@definition{%
    \thm@notefont{}% same as heading font
    \normalfont % body font
}

\renewenvironment{proof}[1][\proofname]{\par
    \normalfont
    \topsep0\p@\@plus3\p@ \trivlist
    \item[\hskip\labelsep\itshape
    #1\@addpunct{.}]\ignorespaces
}{%
    \qed\endtrivlist
}
\makeatother

\usepackage[capitalize, nameinlink, noabbrev]{cleveref}

\newtheorem{theorem}{Theorem}[section]
\newtheorem{lemma}[theorem]{Lemma}
\newtheorem{corollary}[theorem]{Corollary}
\newtheorem{proposition}[theorem]{Proposition}
\theoremstyle{definition}
\newtheorem{definition}[theorem]{Definition}

\newtheorem{remark}[theorem]{Remark}
\usepackage[shortlabels]{enumitem}

\usepackage{empheq}
\definecolor{myblue}{rgb}{.8, .8, 1}

\usepackage[numbers,sort&compress]{natbib}% Citation support using natbib.sty

\bibpunct[, ]{[}{]}{,}{n}{,}{,}% Citation support using natbib.sty
\newcommand{\R}{\mathbb{R}}

\newcommand{\dH}{\mathbf{d}_H}
\newcommand{\dist}{\mathbf{d}}
\newcommand{\sd}{\operatorname{sd}}

\newcommand{\proj}{\operatorname{proj}}
\newcommand{\ballc}{\overline{\mathbb{B}}}

\theoremstyle{plain}

\title{The Reach of a Runner with a Speed Limit:\\ Optimal Turning, Minimum Time,\\ and Who Reaches the Ball First}
\author{
Hassan Saoud\thanks{Department of Mathematics and Natural Sciences, Gulf University for Science and Technology, P.O. Box 7207, Hawally 32093, Kuwait. Email: \texttt{saoud.h@gust.edu.kw}.}
\and
Wassim Daher\thanks{Department of Mathematics and Natural Sciences, Gulf University for Science and Technology, P.O. Box 7207, Hawally 32093, Kuwait.}
}

\begin{document}
\date{}
\maketitle
\begin{abstract}
We study the reachable sets of a controlled sweeping process that models a runner, motivated by a question from football: who reaches the ball first? The runner pushes with a bounded force, is slowed in proportion to his speed, and cannot exceed his top speed. We prove that, in every direction and at every time, exactly one motion goes furthest. Either he pushes straight that way, or he first runs below top speed to turn more sharply, then keeps top speed while turning. A dual certificate, whose multiplier is the price of the speed limit, proves this optimal. Without drag, the problem is that of a heavy chain resting in a round cup. The chain can rest on the wall only up to $60^\circ$, the largest turn a runner at top speed should complete without slowing down. With drag, a formula gives this angle. We also find how long a runner should keep top speed while turning and the minimum time after the turn. The uniform Petrov condition fails, yet the first touch is regular at a positive closing speed. Finally, we answer the football question with bounds that hold under tracking errors. For a simplified example with exact data, the computed bounds favour pressing the ball carrier over retreating.
\end{abstract}

\vspace{0.5cm}
%%%%%%%%%%%%%%%%%%%%%%%%%%%%%


%%%%%%%%%%%%%%%%%%%%%%%%%%%%%
%%%%%%%%%%%%%%%%%%%%%%%%%%%%%%%%%%%%%%%%%%%%%%%%%%%%%%%%%
\section{Introduction}
\label{sec:Introduction}

Sweeping processes were introduced by Moreau~\cite{Moreau1977}: a normal cone keeps the state in a set, which may move and sweep the state along. Controlled sweeping processes add a control to this inclusion. Their minimum time function is characterized by Hamilton--Jacobi inequalities in~\cite{ColomboPalladino2016}, and discontinuous perturbations are treated in~\cite{RiosWolenski2025}. These general results do not give formulas for specific systems. In this paper, we study the reachable sets and the minimum time function of a controlled sweeping process that models a runner, and we prove which motions are optimal. The question behind it comes from football: after a pass, which player reaches the ball first?

To answer it, we describe, for every player and every time, his \emph{reach}: the set of places he can be at that time, that is, his reachable set. His first touch is the first time at which the ball comes within playing distance of his reach. The same sets give the earliest time at which a player can be at a given point. Such arrival times define the dominant regions of~\cite{TakiHasegawaFukumura1996}, in which each point of the pitch belongs to the player who gets there first, and the pitch-control model of~\cite{Spearman2017}.

In sports science, the velocity of a player follows a drag law: he pushes with a bounded force and is slowed in proportion to his speed. In one dimension, this is the law of motion of Keller's theory of running~\cite{Keller1973,Keller1974}. It was refined with the energy of the runner in~\cite{AftalionBonnans2014,Aftalion2017}, and extended to curved tracks in~\cite{AftalionMartinon2019}. Under the drag law the reach is a disc at every time, with an explicit centre and radius~\cite{FujimuraSugihara2005}, so the first touch reduces to comparing distances with radii. In control, the same law is known as the isotropic rocket, and minimum-time interception for it was studied in~\cite{Bakolas2014,BuzikovMayer2024}. In~\cite{Narizuka2023,Renkin2022}, the authors compared motion models of this kind with tracking data.

Real players also have a top speed, which they reach in a few seconds and then hold. In~\cite{Zhao2025}, the authors study a pursuit--evasion game in which a pursuer with a speed cap and no drag captures an evader in minimum time. They give the discs of reach before saturation, and their Lemma~5 states that once the pursuer reaches top speed, it keeps a constant velocity. We maximize instead the progress along a direction in a given time. The two problems meet when the target moves along a known path, since the fastest capture goes furthest along an outer normal of the reach at the capture point. Remark~\ref{rem:zhao} gives simple conditions under which the fastest capture then slides along the speed limit, so that its velocity does not stay constant at top speed. In~\cite{Baez2024}, minimum-time paths are computed with Euclidean bounds on speed and acceleration, among controls made of at most two constant pushes. In~\cite{BhatVenkatraman2009}, the authors characterize the optimal planar turns of a particle with bounded acceleration and no speed limit, and prove their optimality for small changes of heading. In~\cite{CarozzaJohnsonMorgan2010}, the authors consider bounded acceleration without speed limit and without drag, and find that the velocity of the fastest runner moves along catenaries, as a hanging cable does.

In our model, the velocity $v$ of a player obeys
\begin{equation}\label{eq:law}
\dot v+\beta v+N_K(v)\ni u,\qquad |u|\le\alpha,\qquad K=\ballc(0,s),
\end{equation}
where $u$ is the control, which we call the push, $\beta\ge0$ the drag, $s$ the top speed and $N_K$ the normal cone of the disc $K$. This is a controlled sweeping process with the fixed set $K$. Since the operator $\beta I+N_K$ is maximal monotone, each push gives exactly one motion (Theorem~\ref{thm:motion}). The normal cone keeps the velocity in $K$: at top speed, it removes the part of the push that would increase the speed. So a player at top speed can still turn or slow down, but pushing harder in his running direction does not make him faster. If the top speed $s$ is at least the drag speed $V=\alpha/\beta$, the speed limit never comes into play, and the reach is the disc of the drag law. We therefore study the case $s<V$, where the speed limit shapes the reach. We work in the plane, which is no restriction, since in higher dimension the problem reduces to a plane (Remark~\ref{rem:space}).

Our main result (Theorem~\ref{thm:allhorizons}) concerns every direction $e$ and every horizon, that is, every time available to the player. It shows that the motion that goes furthest along $e$ is unique. It is either the constant push or a \emph{turning motion}. In a turning motion, the player first cuts inside the speed limit: he moves below his top speed, where he can turn more sharply. He reaches top speed again at a junction, keeps it while his direction turns, which we call the slide, and then runs straight. Before the turn is complete, the final angle of the slide decreases continuously as the horizon grows. The key step is a comparison: when two optimal motions from the same velocity end their slide at the same angle, they end it at the same time. As a consequence, a runner at top speed who must turn should keep his top speed exactly up to an explicit horizon. He should slow down at once when he must turn by more than the angle $\gamma$ with $\cos\gamma=\beta s/\alpha$ (Corollary~\ref{cor:slidetime}). The main result also gives the speed at which a player closes on the ball, at every horizon. It is read off the final velocity of the motion that goes furthest towards the ball (Corollary~\ref{cor:rate} and Theorem~\ref{thm:touch}).

The other results prepare this one or use it. First, during an explicit window, the time during which a player can push at full strength without reaching top speed, the reach is exactly the drag disc. Afterwards, it lies between two discs with the same centre (Theorem~\ref{thm:reach}). Second, a dual certificate of Mangasarian--Arrow type~\cite{Mangasarian1966,ArrowKurz1970} proves a motion optimal (Theorem~\ref{thm:cert}). We state it for any closed convex speed set and any compact convex push set. Third, turning motions are optimal whenever the price of the speed limit at the junction, that is, its Lagrange multiplier there, is nonnegative (Theorem~\ref{thm:turning}). Without drag, the problem is that of a heavy chain resting in a circular cup, and the interior arcs are catenaries (Corollary~\ref{cor:chain}). The chain can rest on the wall only up to $60^\circ$, which is also the largest turn that a runner at top speed should complete without slowing down. With drag, this angle becomes an explicit $\varphi^*$ (Corollaries~\ref{cor:front} and~\ref{cor:onlyif}). Experiments on changes of direction show a threshold of the same kind: braking plays a limited role up to $45^\circ$ and a prominent one from $60^\circ$~\cite{DosSantos2018}. These experiments measure forces, not optimal motions.

Fourth, once the turn is complete, the optimal motion is a turning motion whose junction exists and is unique for every initial velocity and every direction (Theorem~\ref{thm:synthesis}). This gives the reach exactly after a computable time $\bar T$, after which its boundary moves outwards at top speed (Corollary~\ref{cor:huygens}). It also gives the \emph{turning lag}, the time a player loses against one already running at top speed in the right direction. Fifth, we prove the regularity of the first touch under a local Petrov condition, at every horizon. We give a formula for the minimum time to far targets, computable by one-dimensional root finding and quadrature. Its Hamilton--Jacobi equation is the first integral of the optimal motions (Section~\ref{sec:mintime}). Far from the player, this minimum time exceeds the simplified arrival time of pitch-control models by the turning lag (Remark~\ref{rem:pitch}). Finally, we give bounds on who reaches the ball first that remain valid under tracking errors (Section~\ref{sec:football}). On a stylized example with exact data, the computed bounds favour pressing the carrier over retreating. With tracking errors of realistic size, the comparison is unresolved.

To our knowledge, the following results are new: the main result and its consequences (Theorem~\ref{thm:allhorizons}, Corollaries~\ref{cor:slidetime} and~\ref{cor:rate}, and Theorem~\ref{thm:touch}(c) outside the window); the threshold angle together with the price of the speed limit (Lemma~\ref{lem:slide} and Corollaries~\ref{cor:front} and~\ref{cor:onlyif}); the synthesis after the turn (Theorem~\ref{thm:synthesis} and Corollary~\ref{cor:huygens}); and the minimum time to far targets with its regularity (Theorem~\ref{thm:mintime}). Theorems~\ref{thm:reach} and~\ref{thm:cert} and Propositions~\ref{prop:HJ} and~\ref{prop:sharp} collect known or elementary facts in the form we need. Compared with~\cite{CarozzaJohnsonMorgan2010}, the speed limit is the wall of our cup, and the contact with this wall, the threshold angle and the synthesis are what it adds. We use the theory of maximal monotone operators~\cite{Brezis1973} for well-posedness and convex duality for optimality. Junction conditions between interior and boundary arcs for state constraints of first order go back to~\cite{Maurer1977}, and the maximum principle for state constraints~\cite{HartlSethiVickson1995} gives necessary conditions. For controlled sweeping processes, necessary optimality conditions of Pontryagin type were proved in~\cite{ArroudColombo2018}, with the control acting on the perturbation. In~\cite{CaoMordukhovich2019}, the authors obtain them by discrete approximations, with controls in a nonconvex moving set as well as in the perturbation. In our convex setting, the certificate replaces these conditions, and it gives global optimality and uniqueness directly.

The layout of the paper is as follows. Section~\ref{sec:model} fixes the model. Sections~\ref{sec:window} to~\ref{sec:turning} are devoted to the window, the dual certificate and the turning motions, Section~\ref{sec:synthesis} to the synthesis after the turn, and Section~\ref{sec:short} to the main result. Sections~\ref{sec:mintime} and~\ref{sec:football} treat the minimum time and who reaches the ball first, and Section~\ref{sec:conclusion} states the limits of our results. Appendix~\ref{app:proofs} contains the long proofs of Sections~\ref{sec:synthesis} and~\ref{sec:short}, and Appendix~\ref{app:num} describes the computations.

%%%%%%%%%%%%%%%%%%%%%%%%%%%%%%%%%%%%%%%%%%%%%%%%%%%%%%%%%
\section{The Model}
\label{sec:model}

In this section we fix the model and the notation. Throughout the paper, a player is described by his position $p\in\R^2$ and his velocity $v\in\R^2$. He has five parameters: the top speed $s>0$, the maximal push $\alpha>0$, the drag $\beta\ge0$, the reaction delay $\delta\ge0$ and the reach radius $r>0$. The push $\alpha$ is the largest acceleration he can produce from a standstill. The drag $\beta$ says how quickly he slows down when he stops pushing: after $1/\beta$ seconds he has lost about two thirds of his speed. The reach radius $r$ is the distance at which he can play the ball. We write $V=\alpha/\beta$ for the drag speed, which is the terminal speed under the maximal push ($V=\infty$ if $\beta=0$). We also write $\tilde s=\min(s,V)$ for the effective top speed, $K=\ballc(0,s)$, and $A_\beta(\tau)=(1-e^{-\beta\tau})/\beta$ ($A_0(\tau)=\tau$). We write $\dist(x,C)$ for the distance from a point $x$ to a set $C$, $\dH$ for the Hausdorff distance between sets, and $\ballc(c,\rho)$ for the closed disc with centre $c$ and radius $\rho$.

\begin{definition}[Motions]\label{def:motion}
Let $p_0\in\R^2$ and $v_0\in\R^2$ with $|v_0|\le\tilde s$. A \emph{motion} from $(p_0,v_0)$ is a pair $(p,v)$ with $\dot p=v$, $p(0)=p_0$, $v(0)=v_0$, such that $v$ keeps the value $v_0$ during the delay $[0,\delta]$ and solves~\eqref{eq:law} on $[\delta,\infty)$ for a measurable push $u$ with $|u|\le\alpha$. The \emph{reach} $R(t)$ is the set of positions $p(t)$ over all motions, that is, the reachable set at time $t$.
\end{definition}

During the delay, the push $u=\beta v_0$ is admissible, since $\beta|v_0|\le\beta\tilde s\le\alpha$, and it keeps the velocity. So the delay is part of the same law. A ball released at time $t_r$ from $b_r$ in the direction $e_\theta=(\cos\theta,\sin\theta)$ with speed $\sigma$ rolls with friction $\kappa>0$:
\begin{equation}\label{eq:ball}
b(t)=b_r+\frac{\sigma}{\kappa}\bigl(1-e^{-\kappa(t-t_r)}\bigr)e_\theta,\qquad t\ge t_r .
\end{equation}
The player can touch the ball at time $t$ when $\dist(b(t),R(t))\le r$, and his \emph{first touch} is the smallest such time.

For a unit vector $e$ and $t\ge0$ we write
\begin{equation}\label{eq:J}
J(v_0,e,t)=\max\Bigl\{\int_0^t\langle e,v(\tau)\rangle\,d\tau:\ v\text{ solves~\eqref{eq:law} on }[0,t],\ v(0)=v_0\Bigr\},
\end{equation}
the best progress along $e$ in time $t$ without delay. Since $R(t)$ is convex and compact (Theorem~\ref{thm:reach}(d)), it is the intersection of its supporting half-planes, and for $t\ge\delta$
\begin{equation}\label{eq:support}
\max_{p\in R(t)}\langle p,e\rangle=\langle p_0+\delta v_0,e\rangle+J(v_0,e,t-\delta).
\end{equation}
Knowing $J$ in every direction is therefore knowing the reach. Most of the paper studies $J$, and the delay is dropped whenever it plays no role.

%%%%%%%%%%%%%%%%%%%%%%%%%%%%%%%%%%%%%%%%%%%%%%%%%%%%%%%%%
\section{The Motion Law and the Window}
\label{sec:window}

In this section we recall that~\eqref{eq:law} is well posed and describe its solutions by two constraints on the velocity. We then prove that the reach is a disc during an explicit window and lies between two discs with the same centre afterwards.

\begin{theorem}[The motion law]\label{thm:motion}
\begin{enumerate}[label=(\alph*)]
\item For every measurable push with $|u|\le\alpha$ and every $v_0\in K$, the inclusion~\eqref{eq:law} has a unique Lipschitz solution.
\item A Lipschitz velocity path is produced by some admissible push if and only if $|v(t)|\le s$ for all $t$ and $|\dot v+\beta v|\le\alpha$ almost everywhere.
\item Two velocity paths driven by the same push satisfy $|v(t)-v'(t)|\le e^{-\beta t}|v(0)-v'(0)|$.
\end{enumerate}
\end{theorem}

\begin{proof}
Part (a) holds because $\beta I+N_K$ is maximal monotone~\cite{Brezis1973}.

For (b), let $v$ be a solution and $n=u-\beta v-\dot v\in N_K(v)$ its reaction. At a point where $v$ is differentiable, $v(t\pm h)\in K$ gives $\pm\dot v\in T_K(v)$, hence $\langle n,\dot v\rangle=0$. Below top speed $n=0$ and $\dot v+\beta v=u$. At top speed $n=\mu v/s$ with $\mu\ge0$ and $\langle v,\dot v\rangle=0$, so $\langle u,v\rangle/s=\beta s+\mu$ and
\[
|\dot v+\beta v|^2=|u-n|^2=|u|^2-2\mu(\beta s+\mu)+\mu^2=|u|^2-2\mu\beta s-\mu^2\le\alpha^2 .
\]
Conversely, if $v$ satisfies both constraints, the push $u=\dot v+\beta v$ is admissible and $u-\beta v-\dot v=0\in N_K(v)$. For (c), monotonicity of $N_K$ gives $\frac12\frac{d}{dt}|v-v'|^2\le-\beta|v-v'|^2$.
\end{proof}

By (b), we describe a motion by its velocity alone. We call a Lipschitz velocity \emph{admissible} if $|v|\le s$ and $|\dot v+\beta v|\le\alpha$, and its push is then $u=\dot v+\beta v$.

For $t\ge\delta$ write $\tau=t-\delta$, $c(t)=p_0+\delta v_0+A_\beta(\tau)v_0$ and $\rho(t)=\tau-A_\beta(\tau)$, and for $t\le\delta$ put $c(t)=p_0+tv_0$ and $\rho(t)=0$. Both are continuous at $\delta$. Define the \emph{window} $t^*=\infty$ if $s\ge V$, and otherwise
\[
t^*=\frac1\beta\ln\frac{V-|v_0|}{V-s}\quad(\beta>0),\qquad t^*=\frac{s-|v_0|}{\alpha}\quad(\beta=0).
\]
The centre $c(t)$ is where the player would drift if he stopped pushing after his delay. The quantity $\rho(t)$, multiplied by a speed, is how far a push can carry him away from that drift. The window $t^*$ is how long he can push at full strength in any direction without reaching top speed.

\begin{theorem}[The window and the two discs]\label{thm:reach}
\begin{enumerate}[label=(\alph*)]
\item For $t\le\delta$, $R(t)=\{p_0+tv_0\}$.
\item For $t\ge\delta$, $\ballc\bigl(c(t),\tilde s\rho(t)\bigr)\subset R(t)\subset\ballc\bigl(c(t),V\rho(t)\bigr)$ (with $V\rho(t)=\alpha\tau^2/2$ when $\beta=0$).
\item For $\delta\le t\le\delta+t^*$, $R(t)=\ballc\bigl(c(t),V\rho(t)\bigr)$.
\item $R(t)$ is convex and compact, and $\dH\bigl(R(t),R(t')\bigr)\le s|t-t'|$.
\end{enumerate}
\end{theorem}

\begin{proof}
Compare with the drag law without cap, $\dot y=w$, $\dot w+\beta w=u$, started after the delay at $(p_0+\delta v_0,v_0)$. By variation of constants, the velocity $w(\xi)$ at the time $\xi$ after the delay and the position $y(\tau)$ at the time $t=\delta+\tau$ are
\[
w(\xi)=e^{-\beta\xi}v_0+\int_0^\xi e^{-\beta(\xi-\zeta)}u(\zeta)\,d\zeta,\qquad y(\tau)=c(t)+\int_0^\tau A_\beta(\tau-\zeta)u(\zeta)\,d\zeta .
\]
Since the kernel $A_\beta\ge0$ is scalar, the integrals obtained with $|u|\le\alpha$ fill exactly the disc of radius $\alpha\int_0^\tau A_\beta=V\rho(t)$, the bound being attained by constant pushes. By Theorem~\ref{thm:motion}(b) the capped motions are the drag motions whose speed stays at most $s$. This gives the outer disc. Drag motions with $|u|\le\beta\tilde s$ have speed at most $e^{-\beta\xi}|v_0|+\tilde s(1-e^{-\beta\xi})\le\tilde s$, so they are admissible, and they fill the disc of radius $\tilde s\rho(t)$. This gives the inner disc. Every drag motion with $|u|\le\alpha$ has speed at most $e^{-\beta\xi}|v_0|+V(1-e^{-\beta\xi})$ (at most $|v_0|+\alpha\xi$ if $\beta=0$), which increases with $\xi$ and stays at most $s$ up to $\xi=t^*$. On the window all drag motions are admissible, which gives (c).

For (d), the admissible velocities form a convex set on which the position at time $t$ depends affinely. Compactness follows from the Arzel\`a--Ascoli theorem, since the constraints are closed under uniform convergence. Indeed, if admissible velocities converge uniformly on $[0,\tau]$, their derivatives converge weakly-* in $L^\infty$, and so do their pushes. A weak-* limit of functions with values in the closed convex disc $\ballc(0,\alpha)$ takes its values in this disc almost everywhere. Finally, restricting a motion, or continuing it at constant velocity (with the admissible push $\beta v$), moves its position by at most $s|t-t'|$.
\end{proof}

Part (c) is the drag disc of~\cite{FujimuraSugihara2005,Bakolas2014}, which remains valid as long as the speed limit plays no role.

\begin{proposition}[Sensitivity]\label{prop:sens}
For two initial states of the same player and $t\ge\delta$, the radii in Theorem~\ref{thm:reach} do not depend on the initial state, and
\[
\dH\bigl(R(t;p_0,v_0),R(t;p_0',v_0')\bigr)\le|p_0-p_0'|+\bigl(\delta+A_\beta(t-\delta)\bigr)|v_0-v_0'| ,
\]
with equality inside both windows when the two differences point in the same direction.
\end{proposition}

\begin{proof}
Apply the same push from both states. By Theorem~\ref{thm:motion}(c) the velocities differ by at most $e^{-\beta\xi}|v_0-v_0'|$ at the time $\xi$ after the delay and by $|v_0-v_0'|$ during it, and integrating gives the bound. Inside the windows the two reaches are discs with the same radius, and the distance between their centres is the right-hand side when the differences are parallel.
\end{proof}

\begin{remark}[A player at rest]\label{rem:rest}
If $v_0=0$, the reach is invariant under rotations about $p_0$. Being convex, it is a disc at every time. If $s\ge V$, the window never ends, and its radius is $V\rho(t)$ at every time. If $s<V$, its radius is $V\rho(t)$ up to $\delta+t_1$, where $t_1=\frac1\beta\ln\frac{V}{V-s}$ ($t_1=s/\alpha$ if $\beta=0$) is the time to reach top speed, and it then grows at the rate $s$. Indeed, the constant push towards any direction $e$ reaches $se$ at $t_1$, and the speed never exceeds $s$.
\end{remark}

%%%%%%%%%%%%%%%%%%%%%%%%%%%%%%%%%%%%%%%%%%%%%%%%%%%%%%%%%
\section{A Dual Certificate}
\label{sec:cert}

After the window, we describe the reach through its support function~\eqref{eq:J}, the value of a convex optimal control problem with a state constraint. The following certificate is a sufficiency principle of Mangasarian--Arrow type~\cite{Mangasarian1966,ArrowKurz1970} for such problems, in which the state constraint enters through the multiplier $\eta$. We include its short proof, since we use the dual formula~\eqref{eq:dual}, the uniqueness statement and the weak duality of Remark~\ref{rem:weak}.

\begin{theorem}[Dual certificate]\label{thm:cert}
Let $K$ be closed and convex and $U$ compact and convex, and call a Lipschitz velocity admissible if $v(\tau)\in K$ and $\dot v+\beta v\in U$ almost everywhere. Let $v^*$ be admissible on $[0,t]$, with $v^*(0)=v_0$ and $u^*=\dot v^*+\beta v^*$. Suppose there are a Lipschitz $\lambda:[0,t]\to\R^2$ and a bounded measurable $\eta:[0,t]\to\R^2$ such that
\begin{enumerate}[label=(\alph*)]
\item $\lambda(t)=0$ and $\dot\lambda=\beta\lambda-e+\eta$ almost everywhere;
\item $\eta(\tau)\in N_K(v^*(\tau))$ almost everywhere;
\item $\langle\lambda,u^*\rangle=\max_{u\in U}\langle\lambda,u\rangle$ almost everywhere.
\end{enumerate}
Then $v^*$ maximizes $\int_0^t\langle e,v\rangle\,d\tau$ among admissible velocities from $v_0$, and with $h_U$, $h_K$ the support functions of $U$ and $K$,
\begin{equation}\label{eq:dual}
J(v_0,e,t)=\langle\lambda(0),v_0\rangle+\int_0^t\bigl(h_U(\lambda)+h_K(\eta)\bigr)\,d\tau .
\end{equation}
If moreover $K=\ballc(0,s)$, $U=\ballc(0,\alpha)$, and $\eta\ne0$ almost everywhere on the set where $\lambda=0$, then $v^*$ is the only maximizer.
\end{theorem}

\begin{proof}
For an admissible $v$ write $w=v-v^*$ and $u=\dot v+\beta v$. Since $w(0)=0$ and $\lambda(t)=0$, integration by parts and (a) give
\[
\int_0^t\langle\lambda,u-u^*\rangle\,d\tau=\int_0^t\langle\lambda,\dot w+\beta w\rangle\,d\tau=\int_0^t\langle\beta\lambda-\dot\lambda,w\rangle\,d\tau=\int_0^t\langle e-\eta,w\rangle\,d\tau ,
\]
hence
\[
\int_0^t\langle e,v-v^*\rangle\,d\tau=\int_0^t\langle\lambda,u-u^*\rangle\,d\tau+\int_0^t\langle\eta,v-v^*\rangle\,d\tau\le0 ,
\]
the first integrand being nonpositive by (c) and the second by (b). The same integration by parts applied to $v^*$ gives
\[
\int_0^t\langle e,v^*\rangle\,d\tau=\langle\lambda(0),v_0\rangle+\int_0^t\langle\lambda,u^*\rangle\,d\tau+\int_0^t\langle\eta,v^*\rangle\,d\tau ,
\]
and (c), (b) identify the last two integrands with $h_U(\lambda)$ and $h_K(\eta)$. If $v$ is also optimal, both integrands in the previous display vanish. For the disc $U$ this forces $u=\alpha\lambda/|\lambda|=u^*$ where $\lambda\ne0$. For the disc $K$, a nonzero $\eta\in N_K(v^*)$ is a positive multiple of $v^*$ with $|v^*|=s$, and $\langle\eta,v-v^*\rangle=0$ then forces $v=v^*$. So $\dot w+\beta w=0$ almost everywhere where $\lambda\ne0$, and $w=0$, hence $\dot w=0$ almost everywhere, where $\eta\ne0$. These two sets cover $[0,t]$ up to a null set, so $\dot w=-\beta w$ almost everywhere and $w\equiv0$.
\end{proof}

In optimal control, $\lambda$ is the adjoint variable, or costate, and $\eta$ is the Lagrange multiplier of the state constraint $v\in K$. In economics such multipliers are called shadow prices, and we follow this usage: we call $\lambda$ the \emph{price of velocity} and $\eta$ the \emph{price of the speed limit}. The integral $\int_0^t|\eta|\,d\tau$ measures what a higher top speed is worth (Remark~\ref{rem:weak}). Solved backwards from $\lambda(t)=0$, the adjoint equation (a) gives $\lambda(\tau)=\int_\tau^t e^{-\beta(\sigma-\tau)}(e-\eta(\sigma))\,d\sigma$. So one more unit of velocity at time $\tau$ helps the progress at every later moment, but less and less, because the drag slowly takes it away. When the player runs at top speed, part of this extra speed is lost to the speed limit, and $\eta$ measures that part. Condition (b) says that the speed limit has a price only when the player runs at top speed. Together, (a) and (b) read $\dot\lambda-\beta\lambda+e\in N_K(v^*)$, with the same normal cone that drives the law~\eqref{eq:law}. Condition (c) says that the player always pushes in the direction in which velocity is worth most. For the disc $U=\ballc(0,\alpha)$, this means $u^*=\alpha\lambda/|\lambda|$ wherever $\lambda\ne0$. The price of the speed limit is not a physical force: with the push $u^*=\dot v^*+\beta v^*$, the reaction of the speed limit in~\eqref{eq:law} is zero along $v^*$. In the chain picture of Corollary~\ref{cor:chain}, $\eta$ is the reaction of the wall.

No smoothness of $K$ or $U$ is used, so the certificate applies to polygons, ellipses and sets with corners. For general sets, however, the admissible velocities of Theorem~\ref{thm:cert} need not be the motions of the law~\eqref{eq:law}. With $\beta=0$, $K=\{v_1\le0\}$, $U=\{(1,0)\}$ and $v_0=0$, the law gives $v\equiv0$, which is not admissible. For the discs the two coincide by Theorem~\ref{thm:motion}(b), and only the uniqueness statement uses their strict convexity.

\begin{remark}[Weak duality]\label{rem:weak}
The first identity in the proof holds for any admissible $v$ from any initial velocity $v_0'$, with the same $\lambda$ and $\eta$: $\int\langle e,v\rangle=\langle\lambda(0),v_0'\rangle+\int\langle\lambda,u\rangle+\int\langle\eta,v\rangle$. Since $\langle\lambda,u\rangle\le h_U(\lambda)$ and $\langle\eta,v\rangle\le h_K(\eta)$, every pair $(\lambda,\eta)$ satisfying (a) gives the upper bound $J(v_0',e,t)\le\langle\lambda(0),v_0'\rangle+\int(h_U(\lambda)+h_K(\eta))$. For the pair of Theorem~\ref{thm:cert}, the bound is attained at $v_0'=v_0$ by~\eqref{eq:dual}, so $\lambda(0)$ is a supergradient of $J(\cdot,e,t)$ at $v_0$. The restriction of the pair to $[\tau,t]$ certifies the rest of $v^*$, so $\lambda(\tau)$ is likewise a supergradient of $J(\cdot,e,t-\tau)$ at $v^*(\tau)$. For $K=\ballc(0,s)$, the same identity with the disc of radius $s'\ge|v_0|$ in place of $K$ shows that replacing the top speed $s$ by $s'$ changes $J(v_0,e,t)$ by at most $(s'-s)\int_0^t|\eta|\,d\tau$.
\end{remark}

%%%%%%%%%%%%%%%%%%%%%%%%%%%%%%%%%%%%%%%%%%%%%%%%%%%%%%%%%
\section{Turning Motions}
\label{sec:turning}

In this section we construct the turning motions, which are the candidates for the support function. With Theorem~\ref{thm:cert}, we prove that they are optimal whenever the price of the speed limit at the junction is nonnegative. From now on $K=\ballc(0,s)$, $U=\ballc(0,\alpha)$ and $s<V$. Take coordinates with $e=(1,0)$, and write
\[
a_\perp=\sqrt{\alpha^2-\beta^2s^2},\quad \omega=\frac{a_\perp}{s},\quad k=\frac{\beta s}{a_\perp},\quad \nu(\theta)=(\cos\theta,\sin\theta),\quad \hat t(\theta)=(\sin\theta,-\cos\theta).
\]
The \emph{sideways grip} $a_\perp$ is the push left for turning once the push needed to hold top speed against the drag is spent. The rate $\omega$ is the fastest rate at which a player at top speed can rotate his velocity. The ratio $k$ compares the push spent against the drag with the grip, and $k=0$ without drag. The push
\[
u^*(\theta)=\beta s\,\nu(\theta)+a_\perp\hat t(\theta)=\alpha\,\nu(\theta-\gamma),\qquad \cos\gamma=\frac{\beta s}{\alpha},\quad\gamma\in(0,\pi/2],
\]
holds top speed at the angle $\theta$ and rotates the velocity towards $e$ at the rate $\omega$. Finally, for $0\le\theta_{\rm end}\le\chi<\pi/2$ put
\[
\lambda_J(\chi,\theta_{\rm end})=\frac{\cos\theta_{\rm end}-\cos\chi}{\omega\,a_\perp}\,u^*(\chi),\qquad M(\chi,\theta_{\rm end})=(k^2+2)\cos\chi-k\sin\chi-(k^2+1)\cos\theta_{\rm end}.
\]

\begin{lemma}[The slide]\label{lem:slide}
The \emph{slide} from $s\nu(\chi)$ is the motion $v(\tau)=s\nu(\theta(\tau))$ with $\theta(\tau)=\chi-\omega\tau$; it is admissible with push $u^*(\theta)$. Along it, with $0\le\theta_{\rm end}\le\theta\le\chi<\pi/2$, the functions
\[
\lambda=\frac{\cos\theta_{\rm end}-\cos\theta}{\omega a_\perp}\,u^*(\theta),\qquad m=M(\theta,\theta_{\rm end})
\]
satisfy $\dot\lambda=\beta\lambda-e+m\,\nu(\theta)$, and $\lambda=0$ at $\theta=\theta_{\rm end}$. Moreover $M(\cdot,\theta_{\rm end})$ is decreasing on $[0,\pi/2]$.
\end{lemma}

\begin{proof}
Since $\dot\theta=-\omega$, $\dot v=a_\perp\hat t$ and $\dot v+\beta v=u^*$, with $|u^*|=\alpha$. Write $\lambda=g\,u^*$ with $g=(\cos\theta_{\rm end}-\cos\theta)/(\omega a_\perp)$, so that $\dot g=-\sin\theta/a_\perp$ and $\dot u^*=\omega(\beta s\,\hat t-a_\perp\nu)$. Using $e=\cos\theta\,\nu+\sin\theta\,\hat t$ and $\omega s=a_\perp$, the $\hat t$-components of $\dot\lambda$ and of $\beta\lambda-e+m\nu$ are both $\beta g a_\perp-\sin\theta$, and equality of the $\nu$-components amounts to
\[
m=\cos\theta-k\sin\theta-g\,\frac{\alpha^2}{s}=\cos\theta-k\sin\theta-(1+k^2)(\cos\theta_{\rm end}-\cos\theta)=M(\theta,\theta_{\rm end}).
\]
Finally $\partial_\theta M=-(k^2+2)\sin\theta-k\cos\theta<0$ on $(0,\pi/2]$.
\end{proof}

\begin{definition}[Turning motion]\label{def:turning}
A \emph{turning motion} with junction angle $\chi\in[0,\pi/2)$, junction time $\tau_J\in[0,t]$ and final angle $\theta_{\rm end}\in[0,\chi]$ consists of three pieces.
\begin{enumerate}[label=(\roman*)]
\item An \emph{interior arc} on $[0,\tau_J]$, driven by the push $\alpha\lambda/|\lambda|$ with
\begin{equation}\label{eq:arcprice}
\lambda(\tau)=e^{-\beta(\tau_J-\tau)}\lambda_J(\chi,\theta_{\rm end})+A_\beta(\tau_J-\tau)\,e ,
\end{equation}
and reaching $v(\tau_J)=s\nu(\chi)$.
\item The slide from $s\nu(\chi)$, for the time $(\chi-\theta_{\rm end})/\omega$.
\item If $\theta_{\rm end}=0$, the \emph{straight run} $v=se$ up to time $t$; if $\theta_{\rm end}>0$, the slide ends exactly at $t$.
\end{enumerate}
By convention the constant push $u=\alpha e$ on $[0,t]$, whose price is $\lambda(\tau)=A_\beta(t-\tau)e$, is also a turning motion, without junction.
\end{definition}

The interior arc is the \emph{cut inside}: the player gives up top speed in order to turn faster. The number $M(\chi,\theta_{\rm end})$ is the price of the speed limit at the junction, since $\eta=M(\theta,\theta_{\rm end})\nu(\theta)$ along the slide (Lemma~\ref{lem:slide}). For the player, $M\ge0$ at the junction means that top speed is still worth having there, so he should keep it and slide. If $M$ were negative, he would gain by slowing down to turn more sharply. In the language of state constraints~\cite{Maurer1977,HartlSethiVickson1995}, the slide followed by the straight run is a boundary arc, and the junction is its entry point.

\begin{theorem}[Turning motions are optimal]\label{thm:turning}
\begin{enumerate}[label=(\alph*)]
\item If a turning motion with a junction is admissible, that is $|v|\le s$ on its interior arc, and $M(\chi,\theta_{\rm end})\ge0$, it is the only optimal motion, and
\[
J(v_0,e,t)=\int_0^{\tau_J}\langle e,v\rangle\,d\tau+\frac{s}{\omega}\bigl(\sin\chi-\sin\theta_{\rm end}\bigr)+s\Bigl(t-\tau_J-\frac{\chi}{\omega}\Bigr)_{\!+} .
\]
\item Along it, $H=\langle e,v\rangle+\alpha|\lambda|-\beta\langle\lambda,v\rangle$ is constant and equal to $s\cos\theta_{\rm end}$.
\item The interior arc is explicit up to one elementary integral: with $B(q)=(e^{\beta q}-1)/\beta$ ($B(q)=q$ if $\beta=0$) and $\lambda_J=\lambda_J(\chi,\theta_{\rm end})$, for $0\le q\le\tau_J$,
\[
v(\tau_J-q)=e^{\beta q}\Bigl(s\nu(\chi)-\alpha\int_0^{B(q)}\frac{\lambda_J+b\,e}{|\lambda_J+b\,e|}\,\frac{db}{(1+\beta b)^2}\Bigr).
\]
\item The constant push is optimal exactly when it is admissible. Then $J=A_\beta(t)\langle v_0,e\rangle+V(t-A_\beta(t))$ ($t\langle v_0,e\rangle+\alpha t^2/2$ if $\beta=0$), the support of the outer disc of Theorem~\ref{thm:reach}; otherwise $J$ is strictly smaller.
\end{enumerate}
\end{theorem}

\begin{proof}
(a) Apply Theorem~\ref{thm:cert} with the following $\lambda$ and $\eta$: on the interior arc, $\lambda$ as in~\eqref{eq:arcprice} and $\eta=0$; on the slide, $\lambda$ and $\eta=m\nu$ as in Lemma~\ref{lem:slide}; on the straight run, $\lambda=0$ and $\eta=e$. On the arc, $\dot\lambda=\beta\lambda-e$ by differentiation. At $\tau_J$, $\lambda$ is continuous by the choice of $\lambda_J$. Lemma~\ref{lem:slide} gives condition (a) on the slide, and on the straight run $0=\beta\cdot0-e+e$. Condition (b) holds because $\eta=0$ inside the disc, $m\ge M(\chi,\theta_{\rm end})\ge0$ on the slide by monotonicity of $M$, and $\eta=e=v/s$ on the straight run. Condition (c) holds because the push is $\alpha\lambda/|\lambda|$ on the arc and $\lambda$ is a nonnegative multiple of $u^*$ on the slide. Finally $\langle\lambda_J,e\rangle\ge0$, so $\langle\lambda(\tau),e\rangle\ge A_\beta(\tau_J-\tau)>0$ for $\tau<\tau_J$, and on the slide $\lambda$ vanishes only at its end. On the straight run $\eta=e\ne0$. Theorem~\ref{thm:cert} gives optimality and uniqueness, and the value is computed piece by piece.

(b) On the arc, with $\dot v=\alpha\lambda/|\lambda|-\beta v$ and $\dot\lambda=\beta\lambda-e$,
\[
\dot H=\langle e-\beta\lambda,\dot v\rangle+\langle\alpha\hat\lambda-\beta v,\dot\lambda\rangle=\langle e-\beta\lambda,\alpha\hat\lambda-\beta v\rangle-\langle\alpha\hat\lambda-\beta v,e-\beta\lambda\rangle=0,\qquad \hat\lambda=\lambda/|\lambda|.
\]
On the slide, $v=s\nu(\theta)$ and $\lambda=g\,u^*(\theta)$. Since $|u^*|=\alpha$ and $\langle u^*,\nu\rangle=\beta s$, $H=s\cos\theta+g(\alpha^2-\beta^2s^2)=s\cos\theta+s(\cos\theta_{\rm end}-\cos\theta)$. On the straight run $H=s$. Since $\lambda$ and $v$ are continuous, $H$ is constant.

(c) Variation of constants backwards from the junction gives $v(\tau_J-q)=e^{\beta q}\bigl(s\nu(\chi)-\alpha\int_0^qe^{-\beta r}\hat\lambda(\tau_J-r)\,dr\bigr)$, and $\lambda(\tau_J-r)=e^{-\beta r}(\lambda_J+B(r)e)$. The substitution $b=B(r)$ gives the formula. The integrand is a rational function of $b$ and of the square root of a quadratic in $b$, so the integral is elementary.

(d) Without the cap the position is $c(t)+\int_0^tA_\beta(t-\tau)u(\tau)\,d\tau$ (proof of Theorem~\ref{thm:reach}), and $A_\beta>0$ on $(0,t]$, so $u=\alpha e$ almost everywhere is the only maximizer of $\langle e,\cdot\rangle$. If it is admissible it is optimal under the cap. If not, every admissible motion has $u\ne\alpha e$ on a set of positive measure, and its value is strictly smaller than the uncapped maximum.
\end{proof}

\begin{corollary}[Sliding at top speed]\label{cor:front}
Let $v_0=s\nu(\varphi)$ with $0\le\varphi<\pi/2$, and $\theta_{\rm end}=\max(\varphi-\omega t,0)$. If $M(\varphi,\theta_{\rm end})\ge0$, the slide is the only optimal motion and
\[
J(v_0,e,t)=\frac{s}{\omega}\bigl(\sin\varphi-\sin\theta_{\rm end}\bigr)+s\Bigl(t-\frac{\varphi}{\omega}\Bigr)_{\!+} .
\]
The condition holds for every horizon exactly when $\varphi\le\varphi^*(k)$, where
\[
\varphi^*(k)=\arccos\frac{k^2+1}{\sqrt{(k^2+2)^2+k^2}}-\arctan\frac{k}{k^2+2},
\]
and then the time lost in turning is $(\varphi-\sin\varphi)/\omega$. In particular $\varphi^*(0)=\pi/3$.
\end{corollary}

\begin{proof}
The slide is the turning motion with $\tau_J=0$ and $\chi=\varphi$, so Theorem~\ref{thm:turning}(a) applies. Since $M(\varphi,\theta_{\rm end})$ increases as $\theta_{\rm end}$ increases, the condition holds for every horizon exactly when $M(\varphi,0)\ge0$, that is $(k^2+2)\cos\varphi-k\sin\varphi\ge k^2+1$. Writing the left-hand side as $\sqrt{(k^2+2)^2+k^2}\,\cos\bigl(\varphi+\arctan\frac{k}{k^2+2}\bigr)$ gives $\varphi\le\varphi^*(k)$. The time lost is $t-J/s$ for $t\ge\varphi/\omega$.
\end{proof}

With the parameters of the example player of Section~\ref{sec:football} ($s=8.5$~m/s, $\alpha=7$~m/s$^2$, $\beta=0.7$~s$^{-1}$, so $k=1.61$), the threshold is $23.1^\circ$. The drag lowers the threshold because the push spent against it is not available for turning.

\subsection{No Drag: A Hanging Chain in a Cup}
\label{subsec:chain}

Without drag, the turning motions have a mechanical interpretation, which also explains the threshold angle $\varphi^*(0)=\pi/3$.

\begin{corollary}[The hanging chain]\label{cor:chain}
Let $\beta=0$.
\begin{enumerate}[label=(\alph*)]
\item Maximizing $\int_0^t\langle e,v\rangle\,d\tau$ over $|v|\le s$, $|\dot v|\le\alpha$, $v(0)=v_0$ is the problem of the equilibrium of a heavy chain of length $\alpha t$, fixed at $v_0$, allowed to fold, lying in a circular cup of radius $s$, with gravity along $e$. Under this correspondence $\lambda$ is the tension, the slide is the chain resting on the wall, $m$ is the reaction of the wall, which can push but not pull, and the straight run is the folded end at the bottom of the cup. The condition $\lambda(t)=0$ says that the free end carries no tension, and condition (c) of Theorem~\ref{thm:cert} says that the chain lies along its tension. So the conditions of Theorem~\ref{thm:cert} are the conditions of equilibrium of the chain, and the theorem says that a chain in equilibrium has the least energy. Theorem~\ref{thm:turning}(b) reads $\alpha|\lambda|=s\cos\theta_{\rm end}-\langle e,v\rangle$: the tension grows linearly with height. A chain whose end is folded at the bottom can rest on the wall only up to $60^\circ$.
\item The interior arcs are catenaries with axis along $e$: with $\lambda_J=(\lambda_1,\lambda_2)$ and $\lambda_2\ne0$,
\[
v(\tau_J-q)=s\nu(\chi)-\alpha\Bigl(\sqrt{(\lambda_1+q)^2+\lambda_2^2}-|\lambda_J|,\ \lambda_2\Bigl[\operatorname{arsinh}\frac{\lambda_1+q}{|\lambda_2|}-\operatorname{arsinh}\frac{\lambda_1}{|\lambda_2|}\Bigr]\Bigr).
\]
\item For a long horizon and $v_0=s\nu(\varphi)$ with $\pi/3<\varphi<\pi$, in units where $s=\alpha=1$ (times in units of $s/\alpha$), the junction angle $\chi\in(0,\pi/3)$ of Theorem~\ref{thm:synthesis} solves
\[
\sin\varphi=\sin\chi+a\Bigl[\operatorname{arcosh}\frac{1-\cos\varphi}{a}-\operatorname{arcosh}\frac{1}{\cos\chi}\Bigr],\qquad a=(1-\cos\chi)\cos\chi ,
\]
the interior arc lasts $\tau_J=\sqrt{(1-\cos\varphi)^2-a^2}-(1-\cos\chi)\sin\chi$, and the turning lag~\eqref{eq:lag} is
\begin{multline*}
\Delta=\chi-\sin\chi+\tfrac12\Bigl[(1-\cos\varphi)\sqrt{(1-\cos\varphi)^2-a^2}-(1-\cos\chi)^2\sin\chi\Bigr]\\
+\tfrac12\,a^2\Bigl(\operatorname{arcosh}\frac{1-\cos\varphi}{a}-\operatorname{arcosh}\frac1{\cos\chi}\Bigr).
\end{multline*}
\end{enumerate}
\end{corollary}

\begin{proof}
(a) Parametrize the chain by arc length $l=\alpha\tau$. Folding allowed means $|dx/dl|\le1$, which is $|\dot v|\le\alpha$, and the potential energy $-\int\langle e,x\rangle\,dl=-\alpha\int\langle e,v\rangle\,d\tau$ is minimal exactly when $\int\langle e,v\rangle$ is maximal. The adjoint equation $\dot\lambda=-e+m\nu$ is the balance of a piece of chain under its weight and the reaction of the wall. With the end folded at the bottom ($\theta_{\rm end}=0$), $m=2\cos\theta-1$ on the wall by Lemma~\ref{lem:slide} with $k=0$, which vanishes at $60^\circ$.

(b) With $\beta=0$, $\lambda(\tau_J-q)=\lambda_J+qe$, and integrating $\alpha\lambda/|\lambda|$ gives the formula. Eliminating $q$ gives a hyperbolic cosine.

(c) With $s=\alpha=1$, $\omega=1$ and $\lambda_J=(1-\cos\chi)\hat t(\chi)$, so $|\lambda_J|=1-\cos\chi$ and $\lambda_2=-a$. By (b), the first component of $v$ is $1-|\lambda|$, which equals $\cos\varphi$ when $|\lambda|=1-\cos\varphi$. This gives $\tau_J$, and the second component gives the equation for $\chi$, using $\operatorname{arsinh}(\sqrt{R^2-a^2}/a)=\operatorname{arcosh}(R/a)$. Since $1-\langle e,v\rangle=|\lambda|$ along the whole motion, $\Delta=\int|\lambda|\,d\tau$, which is an elementary integral on the arc and $\chi-\sin\chi$ on the slide.
\end{proof}

Without the cup, the catenary and the hanging cable are those of~\cite{CarozzaJohnsonMorgan2010}.

%%%%%%%%%%%%%%%%%%%%%%%%%%%%%%%%%%%%%%%%%%%%%%%%%%%%%%%%%
\section{The Synthesis for Long Horizons}
\label{sec:synthesis}

In this section we prove that, for long horizons, every optimal motion is a turning motion. By a reflection in the line of $e$, we may take $v_0$ in the closed upper half disc $K^+=\{v\in K:\ v_2\ge0\}$. Angles are then measured in $[0,\pi]$ from $e$, and junction angles are nonnegative.

\begin{theorem}[Optimal turning from every velocity]\label{thm:synthesis}
Let $s<V$. For every unit vector $e$ and every $v_0\in K^+$ there is exactly one turning motion with $\theta_{\rm end}=0$ that is admissible and has $\chi\le\varphi^*$. Its junction angle $\chi(v_0,e)$ and junction time $\tau_J(v_0,e)$ depend continuously on $(v_0,e)$, and for every horizon $t\ge T_{\rm turn}(v_0,e):=\tau_J+\chi/\omega$ it is the only optimal motion, with
\begin{equation}\label{eq:lag}
J(v_0,e,t)=s\bigl(t-\Delta(v_0,e)\bigr),\qquad \Delta(v_0,e)=\frac1s\int_0^{\tau_J}\bigl(s-\langle e,v\rangle\bigr)\,d\tau+\frac{\chi-\sin\chi}{\omega}.
\end{equation}
Moreover $\bar T:=\sup_{v_0,e}T_{\rm turn}(v_0,e)$ is finite.
\end{theorem}

The \emph{turning lag} $\Delta(v_0,e)$ is the time the player loses against one who would be running at top speed along $e$ from the start. After $T_{\rm turn}$, he runs straight along $e$ at top speed.

The proof, given in Appendix~\ref{app:proof61}, builds the optimal motions backwards from the junction and shows that these backward curves cover the upper half disc exactly once.

\begin{corollary}[Sliding beyond the threshold]\label{cor:onlyif}
For $v_0=s\nu(\varphi)$ with $\varphi^*<\varphi<\pi$, the slide is not optimal for long horizons: the optimal motion first cuts inside the speed limit, so that the player starts by slowing down, and rejoins it at a junction angle $\chi<\varphi^*$. Hence, in Corollary~\ref{cor:front}, sliding is optimal for every horizon if and only if $\varphi\le\varphi^*$.
\end{corollary}

The proof, which uses the covering in Step~4 of the proof of Theorem~\ref{thm:synthesis}, is given in Appendix~\ref{app:proof62}.

\begin{corollary}[After the turn, the reach grows at top speed]\label{cor:huygens}
For $t\ge\delta+\bar T$,
\[
R(t)=\bigl\{p:\ \langle p-p_0-\delta v_0,e\rangle\le s\bigl(t-\delta-\Delta(v_0,e)\bigr)\ \text{for every unit vector } e\bigr\},
\]
and $R(t+h)=R(t)+\ballc(0,sh)$ for every $h\ge0$.
\end{corollary}

\begin{proof}
By~\eqref{eq:support} and Theorem~\ref{thm:synthesis}, the support function of $R(t)$ is $\langle p_0+\delta v_0,e\rangle+s(t-\delta-\Delta(v_0,e))$ for $t\ge\delta+\bar T$, which gives the first formula. The support of $R(t+h)$ is that of $R(t)$ plus $sh$, which is the support of $\ballc(0,sh)$.
\end{proof}

The time $\bar T$ can be bounded without computation.

\begin{proposition}[A bound for $\bar T$]\label{prop:Tbar}
Let $s<V$, and let $q_0$ be the duration of the constant push from $-se$ to $se$, that is, $q_0=\frac1\beta\ln\frac{V+s}{V-s}$, and $q_0=2s/\alpha$ if $\beta=0$. Then $\bar T\le q_0+\varphi^*/\omega$.
\end{proposition}

The proof is given in Appendix~\ref{app:proof62}.

For the example player this bound is $4.52$~s, and without drag, with $s=8$~m/s and $\alpha=4$~m/s$^2$, it is $6.09$~s. On a fine grid of junction angles, the formula for $\bar T$ in Step~5 of the proof of Theorem~\ref{thm:synthesis} gives the lower estimates $3.61$~s and $4.34$~s.

\subsection{The Turning Lag}
\label{subsec:lag}

\begin{figure}[tbp]
\centering\includegraphics{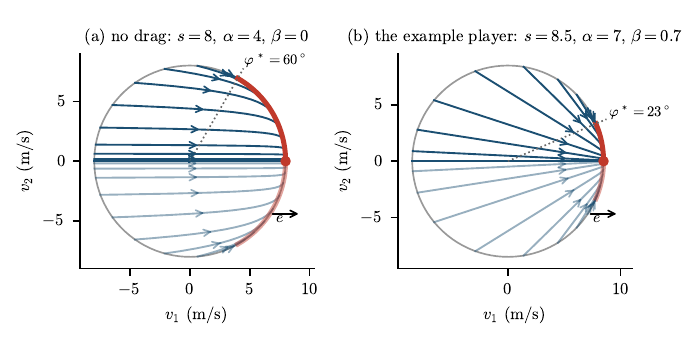}
\caption{Optimal velocity paths for reaching furthest along $e$ (to the right), for long horizons. Each blue interior arc, travelled along the arrows, joins the speed limit (grey circle) on the red arc of angles up to $\varphi^*$. The player then slides to $se$ and runs straight. Every velocity lies on exactly one path (Theorem~\ref{thm:synthesis}). (a) No drag: catenaries. (b) The example player: nearly straight arcs.}\label{fig:synthesis}
\end{figure}

Figure~\ref{fig:synthesis} shows the optimal velocity paths and Figure~\ref{fig:lag} the turning lag. The values below were computed with the method of Appendix~\ref{app:num}. From rest the lag does not depend on the direction: it is $\Delta_0=\frac1\beta-t_1\bigl(\frac Vs-1\bigr)$ with $t_1$ as in Remark~\ref{rem:rest}, and $\Delta_0=s/(2\alpha)$ without drag. For the example player $\Delta_0=0.95$~s. At top speed the lag is $0.02$~s for a turn of $23^\circ$, $0.18$~s for $45^\circ$, $0.95$~s for $90^\circ$, $1.84$~s for $135^\circ$ and $2.22$~s for a full reversal. Sliding at top speed would cost $1.32$~s at $90^\circ$. Without drag the lag at $90^\circ$ grows from $1.00$~s at rest to $1.14$~s at top speed, and the reversal costs $2s/\alpha=4$~s.

Up to the threshold the lag $(\varphi-\sin\varphi)/\omega$ is cubic in the angle, whereas the drag law without cap gives a lag that is quadratic in the angle. This difference is a testable prediction of the model. Turning through a right angle at top speed costs as much as starting from rest, to within $0.001$~s, and so does turning from half speed.

\begin{figure}[tbp]
\centering\includegraphics{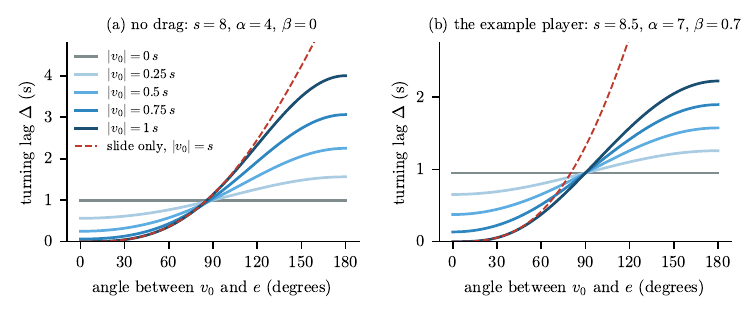}
\caption{The turning lag $\Delta(v_0,e)$ against the angle between $v_0$ and $e$, for five initial speeds. Dashed: sliding at top speed, optimal only up to $\varphi^*$ ($60^\circ$ in (a), $23^\circ$ in (b)).}\label{fig:lag}
\end{figure}

%%%%%%%%%%%%%%%%%%%%%%%%%%%%%%%%%%%%%%%%%%%%%%%%%%%%%%%%%
\section{Before the Turn Is Complete}
\label{sec:short}

Theorem~\ref{thm:reach} gives the reach exactly up to the window, and Theorem~\ref{thm:synthesis} after the turn is complete. In between, the following holds.

\begin{proposition}[Short and intermediate horizons]\label{prop:short}
Let $s<V$, and let $D_\tau$ be the disc of radius $se^{\beta\tau}$ centred at $-V(e^{\beta\tau}-1)e$ (the disc of radius $s$ centred at $-\alpha\tau e$ if $\beta=0$).
\begin{enumerate}[label=(\alph*)]
\item For $t\ge\delta$, the reach and the outer disc of Theorem~\ref{thm:reach} have the same support in the direction $e$ if and only if $v_0\in K\cap D_{t-\delta}$.
\item If the constant push $\alpha e$ from $v_0\in K$ reaches the speed limit at a time $\tau>0$, it does so at an angle $\chi\le\gamma$ from $e$. Hence $M(\chi,\chi)\ge0$, and the constant push stopped at $\tau$ is a turning motion with a junction at $\tau$ and a slide of zero length that satisfies the sign condition of Theorem~\ref{thm:turning}.
\item For any $v_0$, $e$ and $t$, every solution $(\chi,\tau_J)$ of the two equations $v(0)=v_0$ for the turning motion with $\theta_{\rm end}=\max(\chi-\omega(t-\tau_J),0)$, which satisfies $M(\chi,\theta_{\rm end})\ge0$ and has an admissible interior arc, gives the only optimal motion for the horizon $t$, and hence $J(v_0,e,t)$ and, by~\eqref{eq:support}, the exact support of $R(t+\delta)$ in the direction $e$.
\end{enumerate}
\end{proposition}

\begin{proof}
(a) By Theorem~\ref{thm:turning}(d) the supports agree exactly when the constant push is admissible on $[0,t-\delta]$. The constant push moves the velocity along the segment from $v_0$ towards $Ve$ (in the direction $e$ if $\beta=0$), reaching $e^{-\beta\tau}v_0+V(1-e^{-\beta\tau})e$ at time $\tau$. This segment stays in the convex set $K$ exactly when its two ends do, and the end at $\tau=t-\delta$ lies in $K$ exactly when $v_0\in D_{t-\delta}$.

(b) Write $x=e^{-\beta\tau}$ and $v_f=s\nu(\chi)$ for the velocity at $\tau$. Since $v_f-V(1-x)e=xv_0$ and $|v_0|\le s$, we get $s^2-2sV(1-x)\cos\chi+V^2(1-x)^2\le s^2x^2$, that is, after division by $1-x>0$, $2sV\cos\chi\ge s^2(1+x)+V^2(1-x)\ge2s^2$, because $V>s$. So $\cos\chi\ge s/V=\cos\gamma$. If $\beta=0$, the same computation gives $\cos\chi\ge\alpha\tau/(2s)>0$, and $\gamma=\pi/2$. Finally $M(\chi,\chi)=\cos\chi-k\sin\chi\ge0$ exactly when $\chi\le\gamma$, since $\tan\gamma=1/k$.

(c) This is Theorem~\ref{thm:turning}(a), with the convention of Definition~\ref{def:turning} when $\tau_J=t$ and $\lambda_J=0$.
\end{proof}

\begin{figure}[tbp]
\centering\includegraphics{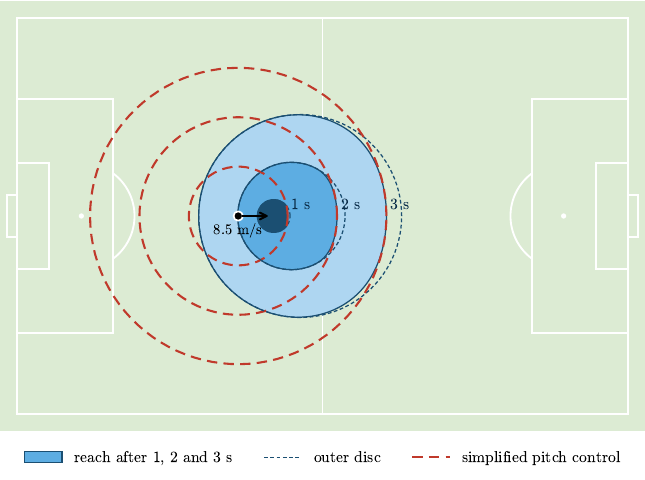}
\caption{The reach of the example player at top speed (8.5~m/s, to the right, no delay) after $1$, $2$ and $3$~s. Thin dashed: the outer disc of Theorem~\ref{thm:reach}. Red dashed: the disc of the simplified arrival time (Remark~\ref{rem:pitch}). The front is at $8.5$, $17$ and $25.5$~m instead of $8.9$, $18.4$ and $28.1$~m. Behind him the reach is the outer disc (Proposition~\ref{prop:short}(a)), and it ends $3.3$~m ahead of his start after $1$~s and $6.8$~m behind it after $3$~s, against $8.5$ and $25.5$~m behind for the simplified disc. Each support value comes from a turning motion checked against Theorem~\ref{thm:turning}.}\label{fig:exactreach}
\end{figure}

Take the example player running at top speed, without delay. At $t=1$, $2$ and $3$~s, part (a) holds in every direction at least $47^\circ$, $70^\circ$ and $109^\circ$ away from his running direction, rounded up to the degree (Figure~\ref{fig:exactreach}).

We now show that the equations of Proposition~\ref{prop:short}(c), together with the constant push, always have a solution, so that the optimal motion is known at every horizon. Let $T_{\rm free}$ be the last time up to which the constant push $\alpha e$ from $v_0$ keeps the velocity in $K$. It is finite because $s<V$.

\begin{theorem}[Optimal turning at every horizon]\label{thm:allhorizons}
Let $s<V$, let $e$ be a unit vector and $v_0\in K$.
\begin{enumerate}[label=(\alph*)]
\item For every $t>0$ the optimal motion is unique. It is the constant push if $t\le T_{\rm free}$. Otherwise it is a turning motion with an admissible interior arc and $M(\chi,\theta_{\rm end})\ge0$.
\item Suppose that $v_0$ is not on the line of $e$, and measure angles from $e$ on the side of $v_0$. Then the constant push leaves $K$ at a point $s\nu(\vartheta_0)$ with $0<\vartheta_0\le\gamma$, and $T_{\rm free}<T_{\rm turn}(v_0,e)$. As $t$ increases from $T_{\rm free}$ to $T_{\rm turn}(v_0,e)$, the final angle $\theta_{\rm end}$ of the optimal motion decreases continuously and strictly from $\vartheta_0$ to $0$.
\end{enumerate}
\end{theorem}

The proof, given in Appendix~\ref{app:proof72}, repeats the backward construction of Theorem~\ref{thm:synthesis} for every final angle of the slide.

\begin{corollary}[How long a runner at top speed should slide]\label{cor:slidetime}
Let $s<V$ and $v_0=s\nu(\varphi)$ with $0<\varphi\le\pi$, and put $\theta_t=\max(\varphi-\omega t,0)$. At the horizon $t>0$, the slide, followed by the straight run if it ends before $t$, is optimal exactly when $M(\varphi,\theta_t)\ge0$. Hence it is optimal at every horizon if $\varphi\le\varphi^*$. If $\varphi^*<\varphi<\gamma$, it is optimal exactly up to the horizon
\[
t_{\rm slide}(\varphi)=\frac1\omega\Bigl(\varphi-\arccos\frac{(k^2+2)\cos\varphi-k\sin\varphi}{k^2+1}\Bigr).
\]
If $\varphi\ge\gamma$, it is optimal at no horizon: the runner should leave the speed limit at once.
\end{corollary}

The proof uses the covering in Step~5 of the proof of Theorem~\ref{thm:allhorizons}, and it is given in Appendix~\ref{app:proof73}. For the example player, $\gamma=31.8^\circ$. A runner at top speed who must turn by $25^\circ$ should slide for horizons up to $t_{\rm slide}=0.43$~s, and one who must turn by $30^\circ$ only up to $0.08$~s. Just beyond $t_{\rm slide}$ the gain from cutting inside is small: at the horizon $1.5\,t_{\rm slide}$ it is $4\times10^{-8}$~m for a turn of $25^\circ$. Theorem~\ref{thm:allhorizons} also gives the rate at which the best progress grows with the horizon, which Section~\ref{sec:mintime} uses for the first touch.

\begin{corollary}[The rate of progress]\label{cor:rate}
Let $s<V$, $v_0\in K$ and $e$ a unit vector. For $\tau>0$, let $v_{\tau,e}$ be the velocity of the optimal motion for the direction $e$ and the horizon $\tau$. Its final value $v_{\tau,e}(\tau)$ depends continuously on $(\tau,e)$, and $J(v_0,e,\cdot)$ is continuously differentiable on $(0,\infty)$, with $\partial J/\partial\tau\,(v_0,e,\tau)=\langle e,v_{\tau,e}(\tau)\rangle$. For a turning motion with a junction, this is the constant $H=s\cos\theta_{\rm end}$ of Theorem~\ref{thm:turning}(b).
\end{corollary}

\begin{proof}
Fix $\tau>0$ and $h>0$. Continuing the optimal motion for the horizon $\tau$ at the constant velocity $v_{\tau,e}(\tau)$, with the admissible push $\beta v_{\tau,e}(\tau)$, gives $J(v_0,e,\tau+h)\ge J(v_0,e,\tau)+h\langle e,v_{\tau,e}(\tau)\rangle$. Restricting the optimal motion for the horizon $\tau+h$ to $[0,\tau]$ gives $J(v_0,e,\tau+h)\le J(v_0,e,\tau)+\int_\tau^{\tau+h}\langle e,v_{\tau+h,e}\rangle\,d\sigma$. In particular, $J$ moves by at most $sh$ when the horizon moves by $h$, and by at most $s\tau|e-e'|$ when $e$ is replaced by $e'$, so it is continuous.

Let $(\tau_n,e_n)\to(\tau,e)$, and extend each $v_{\tau_n,e_n}$ beyond $\tau_n$ by its final value, as above. These velocities are admissible, bounded by $s$, and Lipschitz with constant $\alpha+\beta s$. By the Arzel\`a--Ascoli theorem, a subsequence converges uniformly on bounded intervals to an admissible $w$, since the constraints are closed under uniform convergence (proof of Theorem~\ref{thm:reach}(d)). The values $J(v_0,e_n,\tau_n)$ converge both to $J(v_0,e,\tau)$ and to $\int_0^\tau\langle e,w\rangle\,d\sigma$, so $w$ is optimal on $[0,\tau]$. By Theorem~\ref{thm:allhorizons}(a), $w=v_{\tau,e}$ there, and equicontinuity gives $v_{\tau_n,e_n}(\tau_n)\to v_{\tau,e}(\tau)$. Since every subsequence has a further subsequence with this limit, the whole sequence converges.

Dividing the two bounds by $h$ and letting $h\to0$ gives the right derivative $\langle e,v_{\tau,e}(\tau)\rangle$, because $|v_{\tau+h,e}(\sigma)-v_{\tau+h,e}(\tau+h)|\le(\alpha+\beta s)h$ for $\tau\le\sigma\le\tau+h$. The same two bounds between $\tau-h$ and $\tau$ give the left derivative. Finally, along a turning motion with a junction $H$ is constant, and $\lambda$ vanishes at the end, so $H=\langle e,v_{\tau,e}(\tau)\rangle$.
\end{proof}

If $s\ge V$, the reach is the outer disc at every time (Theorem~\ref{thm:reach}(c)), so $J(v_0,e,\tau)=A_\beta(\tau)\langle v_0,e\rangle+V(\tau-A_\beta(\tau))$. The same formula then holds with the final velocity $e^{-\beta\tau}v_0+V(1-e^{-\beta\tau})e$ of the constant push.

\begin{remark}[Motion in space]\label{rem:space}
The plane is no restriction. Let positions and velocities take values in $\R^N$ with $N\ge3$, and let $K$ and the set of pushes be the balls of radii $s$ and $\alpha$ centred at $0$. Theorem~\ref{thm:motion} and its proof hold unchanged. Let $\Sigma$ be a plane through $0$ that contains $v_0$ and $e$. Since the orthogonal projection $\proj_\Sigma$ is linear and does not increase lengths, it maps every admissible velocity $v$ to an admissible velocity $\proj_\Sigma v$ with $\proj_\Sigma v(0)=v_0$ and $\langle e,\proj_\Sigma v\rangle=\langle e,v\rangle$. Conversely, every admissible velocity in $\Sigma$ is admissible in $\R^N$. So $J(v_0,e,\tau)$ is the same in $\R^N$ as in $\Sigma$. The optimal motion is also the same, and it is still unique. Indeed, if $v$ is optimal in $\R^N$, then $\proj_\Sigma v$ is optimal in $\Sigma$, so $\proj_\Sigma v=v_{\tau,e}$ by Theorem~\ref{thm:allhorizons}(a), or by the proof of Theorem~\ref{thm:turning}(d) if $s\ge V$. The part $v^\perp=v-v_{\tau,e}$ is orthogonal to $\Sigma$, so $|v|^2=|v_{\tau,e}|^2+|v^\perp|^2$ and $|\dot v+\beta v|^2=|\dot v_{\tau,e}+\beta v_{\tau,e}|^2+|\dot v^\perp+\beta v^\perp|^2$. On a constant push or an interior arc, the push of $v_{\tau,e}$ has the full size $\alpha$, so $\dot v^\perp+\beta v^\perp=0$ there, and $v^\perp=0$ since $v^\perp(0)=0$. After the junction, $|v_{\tau,e}|=s$, so $v^\perp=0$ again.

Since $J$ depends on $e$ only through its angle with $v_0$, the support function~\eqref{eq:support} shows that the reach in $\R^N$ is a body of revolution. It is the reach in $\Sigma$ turned about the line through $p_0+\delta v_0$ along $v_0$, and a ball if $v_0=0$. In particular, Theorems~\ref{thm:synthesis}, \ref{thm:allhorizons} and~\ref{thm:mintime} and their corollaries hold in every dimension.
\end{remark}

%%%%%%%%%%%%%%%%%%%%%%%%%%%%%%%%%%%%%%%%%%%%%%%%%%%%%%%%%
\section{The Minimum Time}
\label{sec:mintime}

The question in the title is a minimum time problem. Throughout this section, the state of a player is $x=(p,v)$, with $v\in K$. Since the normal cone of $\R^2\times K$ at $(p,v)$ is $\{0\}\times N_K(v)$, the motion law reads $\dot x\in f(x,u)-N_{\R^2\times K}(x)$, with $f(x,u)=(v,u-\beta v)$ and $|u|\le\alpha$, a controlled Moreau sweeping process with a constant convex set. The first touch of a ball is its minimum time to the moving target $S(t)=\{(p,v):\ |p-b(t)|\le r\}$, which constrains only the position:
\begin{equation}\label{eq:firsttouch}
T=\min\{t\ge t_r:\ \dist(b(t),R(t))\le r\}.
\end{equation}
This description of interception is also used in~\cite{Buzikov2024}, with an algorithm that always converges to the first time when the target moves along a Lipschitz path.

In~\cite{ColomboPalladino2016}, the authors study the minimum time of such processes. Their moving set is compact and uniformly prox-regular, their dynamics are bounded and Lipschitz with convex values, and their target is fixed and closed. They characterize it as the unique continuous solution of two Hamilton--Jacobi inequalities, and prove it continuous under a Petrov-type condition whose coefficient may depend on the distance to the target. Our setting is not covered by the standing hypotheses of~\cite{ColomboPalladino2016} as stated, since the position is unbounded and the target moves, and we do not use their results.

\subsection{Regularity of the First Touch}
\label{subsec:touch}

For a player and a ball path, let $g(t)=\dist(b(t),R(t))-r$, so that the player can touch the ball at time $t$ exactly when $g(t)\le0$.

\begin{theorem}[First touch]\label{thm:touch}
\begin{enumerate}[label=(\alph*)]
\item The function $g$ is continuous, so the first touch $T$ exists whenever the player can reach the ball at all, and $T$ (with $T=\infty$ if he cannot) is lower semicontinuous in the initial state and in the parameters of the ball.
\item The first touches of the outer and inner discs of Theorem~\ref{thm:reach},
\begin{gather*}
T^{\rm out}=\inf\{t\ge t_r:\ |b(t)-c(t)|\le V\rho(t)+r\},\\
T^{\rm in}=\inf\{t\ge t_r:\ |b(t)-c(t)|\le\tilde s\rho(t)+r\},
\end{gather*}
with $\inf\varnothing=\infty$ and both radii equal to $0$ for $t\le\delta$, satisfy $T^{\rm out}\le T\le T^{\rm in}$, and $T=T^{\rm out}$ whenever $T^{\rm out}\le\delta+t^*$.
\item Suppose $t_r<T$ and $\delta<T$, and that $b$ is continuously differentiable near $T$. Let $e^*$ be the unit vector from the point of $R(T)$ nearest to $b(T)$ towards $b(T)$, let $v^*$ be the final velocity of the optimal motion for the direction $e^*$ and the horizon $T-\delta$, and put $\Lambda=\langle v^*-\dot b(T),e^*\rangle$. Then $g'(T)=-\Lambda$, and $\Lambda$ is the speed at which the motion that goes furthest along $e^*$, the only one that reaches the touch point, closes on the ball along $e^*$. If $T\le\delta+t^*$, then $e^*$ is the unit vector $n$ from $c(T)$ to $b(T)$, this motion is the constant push in the direction $n$, and
\[
\Lambda=V\bigl(1-e^{-\beta(T-\delta)}\bigr)+\bigl\langle e^{-\beta(T-\delta)}v_0-\dot b(T),\,n\bigr\rangle
\]
($\Lambda=\alpha(T-\delta)+\langle v_0-\dot b(T),n\rangle$ if $\beta=0$). Suppose that $\Lambda>0$ (a \emph{regular} touch), and let $\Lambda'\in(0,\Lambda)$. Consider changes of the data that move the reach by at most $\varepsilon_1$ and the ball by at most $\varepsilon_2$ at every time of $[t_r,T+1]$. For $\varepsilon_1+\varepsilon_2$ small enough, they change $T$ by at most $(\varepsilon_1+\varepsilon_2)/\Lambda'$.
\item Under the hypotheses of (c), suppose that $g$ has a local minimum $0$ at $T$ (a \emph{grazing} touch, for which $\Lambda=0$). Then arbitrarily small changes of the data delete the touch, and $T$ jumps.
\end{enumerate}
\end{theorem}

\begin{proof}
(a) By Theorem~\ref{thm:reach}(d) and the continuity of $b$, $g$ is continuous. If data $d_n\to d$ and $T(d_n)\to T_\infty<\infty$, then $g(T(d_n);d_n)\le0$ passes to the limit, because the reach depends continuously on the data (Proposition~\ref{prop:sens}). So $T(d)\le T_\infty$, which is lower semicontinuity.

(b) For $t\le\delta$ both discs reduce to the point $c(t)$, which is the reach by Theorem~\ref{thm:reach}(a). So, at every time $t\ge t_r$, the reach lies in the outer disc and contains the inner disc. Before $T^{\rm out}$ the ball is outside the outer disc enlarged by $r$, so outside the reach enlarged by $r$. At $T^{\rm in}$, if it is finite, the ball is inside the inner disc enlarged by $r$. Up to $\delta+t^*$ the outer disc is the reach. The infima are attained when finite, since $b$, $c$ and $\rho$ are continuous.

(c) Since $T>t_r$ is the first touch, $\dist(b(T),R(T))=r>0$. By (a) there is $h_0>0$, with $h_0<T-\delta$ and $h_0<T-t_r$, such that $b$ is continuously differentiable and $b(t)\notin R(t)$ for $|t-T|\le h_0$. For such $t$, let $p^*(t)$ be the point of $R(t)$ nearest to $b(t)$, and $e^*(t)$ the unit vector from $p^*(t)$ towards $b(t)$. With the support function $h_{R(t)}$ of $R(t)$, $\dist(b(t),R(t))=\max_{|e|=1}(\langle b(t),e\rangle-h_{R(t)}(e))$, and the maximum is attained only at $e^*(t)$. Indeed, if $e$ attains it, then $h_{R(t)}(e)\ge\langle p^*(t),e\rangle$ gives $\langle b(t)-p^*(t),e\rangle\ge|b(t)-p^*(t)|$, so $e=e^*(t)$ by the Cauchy--Schwarz inequality. By~\eqref{eq:support}, $g(t)=\max_e\mathcal G(t,e)$ with $\mathcal G(t,e)=\langle b(t)-c_0,e\rangle-J(v_0,e,t-\delta)-r$ and $c_0=p_0+\delta v_0$. By Corollary~\ref{cor:rate} and the remark after it, $\partial_t\mathcal G(t,e)=\langle\dot b(t)-v_{t-\delta,e}(t-\delta),e\rangle$ is continuous in $(t,e)$. Since the maximizer $e^*(t)$ is unique, it depends continuously on $t$, and Danskin's theorem gives $g'(t)=\partial_t\mathcal G(t,e^*(t))$, which is continuous. At $T$ this is $-\Lambda$. The point $p^*(T)$ is the only point of $R(T)$ within $r$ of $b(T)$, and it maximizes $\langle\cdot,e^*\rangle$ on $R(T)$. So the motions that touch the ball at $T$ are those that go furthest along $e^*$. There is only one, by Theorem~\ref{thm:allhorizons}(a) if $s<V$, and by the proof of Theorem~\ref{thm:turning}(d), which does not use $s<V$, if $s\ge V$. If $T\le\delta+t^*$, the reach is the outer disc, so $e^*=n$, and the constant push in the direction $n$, with velocity $e^{-\beta\tau}v_0+V(1-e^{-\beta\tau})n$, is optimal (Theorem~\ref{thm:turning}(d)). This gives the formula.

If $\Lambda>0$, continuity of $g'$ gives $g'\le-\Lambda'$ on $[T-h,T+h]$ for some $h\le\min(h_0,1)$, and $g\ge\mu>0$ on $[t_r,T-h]$ for some $\mu$. The distance from a point to a set is $1$-Lipschitz in the point and, for the Hausdorff distance, in the set. So the changes of the data change $g$ by at most $\varepsilon=\varepsilon_1+\varepsilon_2$ on $[t_r,T+1]$, and if $\varepsilon<\min(\mu,\Lambda'h)$ the first zero moves by at most $\varepsilon/\Lambda'$. Proposition~\ref{prop:sens} gives $\varepsilon_1$ for changes of the initial state.

(d) By (c), $g'(T)=-\Lambda$, so $\Lambda=0$ at a local minimum. Let $h_0$ and $e^*(t)$ be as in the proof of (c). Translating the release point $b_r$ by $\varepsilon e^*(T)$ translates the path of the ball, by~\eqref{eq:ball}. For $|t-T|\le h_0$, the distance formula with $e=e^*(t)$ gives
\[
\dist\bigl(b(t)+\varepsilon e^*(T),R(t)\bigr)\ge\dist\bigl(b(t),R(t)\bigr)+\varepsilon\langle e^*(T),e^*(t)\rangle .
\]
Decrease $h_0$ so that $\langle e^*(T),e^*(t)\rangle\ge1/2$ and $g\ge0$ for $|t-T|\le h_0$. The new gap is then at least $\varepsilon/2$ there, and at least $\mu-\varepsilon$ on $[t_r,T-h_0]$, where $\mu>0$ is the minimum of $g$ on this interval. For $0<\varepsilon<\mu$, the ball is not touched before $T+h_0$, so the first touch jumps by at least $h_0$.
\end{proof}

The condition $\Lambda>0$ is a nontangency condition between the path of the ball and the boundary of the moving reach. The next proposition compares it with Petrov's condition.

\begin{proposition}[Petrov's condition]\label{prop:petrov}
\begin{enumerate}[label=(\alph*)]
\item The uniform Petrov condition, which asks that at every boundary point of the target some push moves the state into the target at a positive rate, fails for this system wherever the velocity relative to the target is tangent to its boundary or points outwards.
\item The minimum time is in general not Lipschitz near the target: for example, without drag, from rest and at a distance $d\le s^2/(2\alpha)$ from a fixed point, $T=\sqrt{2d/\alpha}$ and $\Lambda=\sqrt{2\alpha d}$.
\end{enumerate}
\end{proposition}

\begin{proof}
(a) At a boundary point $(p,v)$ of $S(t)$, with outward unit normal $n$ to the disc of radius $r$ around $b(t)$, the rate of change of $\langle n,p-b(t)\rangle$ is $\langle n,v-\dot b(t)\rangle$. This rate does not depend on the push, because the push acts only on the velocity. It is not negative when the relative velocity is tangent or points outwards. (b) Without drag and from rest the window lasts $s/\alpha$, and inside it the reach is the disc of radius $\alpha t^2/2$ around the starting point. It first contains a point at distance $d$ when $\alpha T^2/2=d$, and its radius then grows at the rate $\alpha T=\sqrt{2\alpha d}$.
\end{proof}

Therefore, the condition $\Lambda>0$ is Petrov's condition imposed only at the point where the fastest motion arrives, which is all a first touch needs. The constant $1/\Lambda$ of Theorem~\ref{thm:touch}(c) blows up at the target, in agreement with (b).

\subsection{The Minimum Time after the Turn}
\label{subsec:after}

Once the turn is complete, Corollary~\ref{cor:huygens} reduces the minimum time to a maximization over directions.

\begin{theorem}[The minimum time after the turn]\label{thm:mintime}
Let $s<V$, let $c_0=p_0+\delta v_0$, let $\Delta$ and $\bar T$ be as in Theorem~\ref{thm:synthesis}, and for $X\ne c_0$ let $e_X$ be the direction of $X-c_0$.
\begin{enumerate}[label=(\alph*)]
\item For a fixed target point $X$ with $|X-p_0|\ge s(\delta+\bar T)$, the minimum time to reach $X$ is
\[
T(X)=\delta+\max_{|e|=1}\Bigl(\frac{\langle X-c_0,e\rangle}{s}+\Delta(v_0,e)\Bigr).
\]
Equivalently, $T(X)=\delta+\bar T+\dist\bigl(X,R(\delta+\bar T)\bigr)/s$. If $|X-p_0|>s(\delta+\bar T)$, the maximum is attained only at the unit vector from the point of $R(\delta+\bar T)$ nearest to $X$ towards $X$.
\item For a moving target with a continuous path $b(t)$, $t\ge t_r$, where $t_r<\delta+\bar T$, if the target is not touched before $\delta+\bar T$ (for instance if $|b(t)-p_0|>st+r$ for $t_r\le t<\delta+\bar T$), the first touch is the first zero in $[\delta+\bar T,\infty)$ of the function of one variable
\[
g(t)=\max_{|e|=1}\bigl(\langle b(t)-c_0,e\rangle+s\Delta(v_0,e)\bigr)-s(t-\delta)-r .
\]
\item For $X$ as in (a),
\[
0\le T(X)-\delta-\frac{|X-c_0|}{s}-\Delta(v_0,e_X)\le\frac{s\bar T^2}{2|X-c_0|}.
\]
In particular $T(X)=\delta+|X-c_0|/s+\Delta(v_0,e_X)+O(1/|X|)$ as $|X|\to\infty$, uniformly in the direction of $X$.
\item In (b), suppose that $\dist(b(t),R(t))>r$ for $t_r\le t\le\delta+\bar T$, let $T$ be the first touch, suppose that $b$ is continuously differentiable near $T$, and let $e^*$ be the unit vector from the point of $R(T)$ nearest to $b(T)$ towards $b(T)$. Then $g'(T)=\langle\dot b(T),e^*\rangle-s$. If $\Lambda=s-\langle\dot b(T),e^*\rangle>0$, then for every $\Lambda'\in(0,\Lambda)$ changes of size $\varepsilon_1$ in the initial position and $\varepsilon_2$ in the path of the target change $T$ by at most $(\varepsilon_1+\varepsilon_2)/\Lambda'$, for $\varepsilon_1+\varepsilon_2$ small enough.
\end{enumerate}
\end{theorem}

\begin{proof}
(a) The speed is at most $s$, so $R(t)\subset\ballc(p_0,st)$ and $X\notin R(t)$ for $t<\delta+\bar T$. For $t\ge\delta+\bar T$, Corollary~\ref{cor:huygens} shows that $X\in R(t)$ exactly when $t$ is at least the right-hand side $M_X$ of the formula. Finally $M_X\ge\delta+\bar T$: taking $e=e_X$ and using $\Delta\ge0$ and $|v_0|\le s$, $M_X\ge\delta+(|X-p_0|-\delta s)/s\ge\delta+\bar T$. Hence $T(X)=M_X$. By Corollary~\ref{cor:huygens}, $X\in R(t)$ for $t\ge\delta+\bar T$ exactly when $\dist(X,R(\delta+\bar T))\le s(t-\delta-\bar T)$, which gives the second formula. If $|X-p_0|>s(\delta+\bar T)$, then $X\notin R(\delta+\bar T)$, and the maximizing direction is unique, as in the proof of Theorem~\ref{thm:touch}(c).

(b) For a convex compact set $C$ and a point $y$, $\dist(y,C)=\max\bigl(0,\max_{|e|=1}(\langle y,e\rangle-h_C(e))\bigr)$. For $t\ge\delta+\bar T$ the support function of $R(t)$ is $\langle c_0,e\rangle+s(t-\delta-\Delta(v_0,e))$, so $\dist(b(t),R(t))\le r$ exactly when $g(t)\le0$. Since $\dist(b(t),R(t))$ is continuous (Theorem~\ref{thm:touch}(a)) and exceeds $r$ before $\delta+\bar T$, $g(\delta+\bar T)\ge0$, so the first time $t\ge\delta+\bar T$ with $g(t)\le0$ is a zero of $g$.

(c) Taking $e=e_X$ in (a) gives the lower bound. For the upper bound, $\Delta(v_0,e)=\bar T-J(v_0,e,\bar T)/s$ by ~\eqref{eq:lag}, and $J(v_0,\cdot,\bar T)$ is the support function of the compact set of displacements in time $\bar T$, which lies in $\ballc(0,s\bar T)$. Hence $\Delta(v_0,e)\le\Delta(v_0,e_X)+\bar T|e-e_X|$. With $y=|e-e_X|$ we have $\langle X-c_0,e\rangle=|X-c_0|(1-y^2/2)$, so for every unit vector $e$
\[
\frac{\langle X-c_0,e\rangle}{s}+\Delta(v_0,e)-\frac{|X-c_0|}{s}-\Delta(v_0,e_X)\le\bar Ty-\frac{|X-c_0|}{2s}\,y^2\le\frac{s\bar T^2}{2|X-c_0|},
\]
and (a) gives the upper bound. Since $|X-c_0|\ge|X|-|c_0|$, the bound is $O(1/|X|)$ uniformly in the direction of $X$.

(d) The hypothesis gives $T>\delta+\bar T$, and near $T$ the function $g$ of (b) is $\dist(b(t),R(t))-r$, since $b(t)\notin R(t)$ there. For horizons $T-\delta\ge\bar T$, the optimal motion in every direction $e$ ends at $se$ (Theorem~\ref{thm:synthesis}). So $v^*=se^*$ in Theorem~\ref{thm:touch}(c), which gives $g'(T)=\langle\dot b(T),e^*\rangle-s$. A change of size $\varepsilon_1$ in the initial position translates the reach by $\varepsilon_1$, so Theorem~\ref{thm:touch}(c) also gives the estimate.
\end{proof}

For the example player, Proposition~\ref{prop:Tbar} gives $s(\delta+\bar T)\le38.4$~m without delay and $40.5$~m with a delay of $0.25$~s. With the computed value $\bar T=3.61$~s these distances are $30.7$~m and $32.8$~m. Take a point $40$~m away from the example player running at top speed, without delay, at $60^\circ$, $120^\circ$ and $170^\circ$ from his running direction. The formula gives $5.1915$, $6.3959$ and $6.9141$~s, against $4.71$~s for a straight run (Appendix~\ref{app:num}).

\begin{remark}[Arrival times in pitch control]\label{rem:pitch}
The simplified arrival time used for instance in~\cite{daSilva2025} lets the player keep his velocity during his delay and then run straight to the point at top speed. In our notation this time is $\delta+|X-c_0|/s$. It is a lower bound for the minimum time to every point $X$ that the player does not pass during his delay. Indeed, his speed is at most $s$ after the delay. The points where it is at most $t$ form the disc $\ballc(c_0,s(t-\delta))$ of Figure~\ref{fig:exactreach}. By Theorem~\ref{thm:mintime}(c), the difference tends to the turning lag $\Delta(v_0,e_X)$ of Section~\ref{subsec:lag} as $|X|\to\infty$. For the three points $40$~m away considered above, the simplified time of $4.71$~s underestimates the minimum time by $0.49$, $1.69$ and $2.21$~s.
\end{remark}

\subsection{The Hamilton--Jacobi Equation}
\label{subsec:HJ}

We now relate the minimum time of Theorem~\ref{thm:mintime} to the first integral of Theorem~\ref{thm:turning}(b).

\begin{proposition}[The Hamilton--Jacobi equation is the first integral]\label{prop:HJ}
Let $s<V$, fix $e$, and write $J(v_0)=J(v_0,e,t)$ for a horizon $t\ge\bar T$.
\begin{enumerate}[label=(\alph*)]
\item $J$ is concave on $K$, and the price $\lambda(0)$ at time zero of the optimal motion from $v_0$ is a supergradient: $J(v_0')\le J(v_0)+\langle\lambda(0),v_0'-v_0\rangle$ for every $v_0'\in K$.
\item $J$ is differentiable in the interior of $K$ with gradient $\lambda(0)$, and at the speed limit its derivative in every direction $d$ pointing into $K$ is $\langle\lambda(0),d\rangle$.
\item Let $X$ be a fixed target point and $T(p,v)$ the minimum time from the state $(p,v)$, without delay, on the open set $|X-p|>s\bar T$. At every state of this set the maximizing direction $e^*$ in Theorem~\ref{thm:mintime}(a) is unique, and $T$ is differentiable (at the speed limit, in the directions allowed by the sweeping process), with gradient $(-e^*/s,\,-\lambda(0)/s)$, where $\lambda$ is the price for the direction $e^*$, and
\[
\min_{w\in\mathcal W(v)}\Bigl(\langle\nabla_pT,v\rangle+\langle\nabla_vT,w\rangle\Bigr)=-1,
\]
where $\mathcal W(v)=\{w:\ |w+\beta v|\le\alpha,\ \text{and }\langle w,v\rangle\le0\text{ if }|v|=s\}$ is the set of velocity derivatives that the sweeping process allows. This equation is the identity $H=s$ of Theorem~\ref{thm:turning}(b) at time zero.
\end{enumerate}
\end{proposition}

\begin{proof}
(a) The pairs (initial velocity, admissible velocity) form a convex set and the objective is linear, so $J$ is concave. By Remark~\ref{rem:weak}, applied with the certificate $(\lambda,\eta)$ of the optimal motion from $v_0$, $J(v_0')\le\langle\lambda(0),v_0'\rangle+\int(h_U(\lambda)+h_K(\eta))$, and the right-hand side is $J(v_0)+\langle\lambda(0),v_0'-v_0\rangle$ by~\eqref{eq:dual}.

(b) By Theorem~\ref{thm:synthesis} the junction $(\chi,\tau_J)$, hence $\lambda(0)=e^{-\beta\tau_J}\lambda_J(\chi,0)+A_\beta(\tau_J)e$, depends continuously on $v_0$. For $v_0$ and $v_0+\varepsilon d$ in $K$, (a) at both points gives $\varepsilon\langle\lambda(0;v_0+\varepsilon d),d\rangle\le J(v_0+\varepsilon d)-J(v_0)\le\varepsilon\langle\lambda(0;v_0),d\rangle$. Dividing by $\varepsilon$ and letting $\varepsilon\to0$ gives the derivative $\langle\lambda(0;v_0),d\rangle$.

(c) By Theorem~\ref{thm:mintime}(a), $T(p,v)=\max_eF(p,v,e)$ with $F=\langle X-p,e\rangle/s+\Delta(v,e)$, and $\Delta(v,e)=t-J(v,e,t)/s$, so by (b) $F$ has the derivative $(-e/s,\,-\lambda(0;v,e)/s)$, continuous in $(p,v,e)$. The maximizer is unique on this set by Theorem~\ref{thm:mintime}(a), so Danskin's theorem gives the derivative of $T$. For the equation, the minimum over $w$ equals $-\langle e^*,v\rangle/s-\max_{w\in\mathcal W(v)}\langle\lambda(0),w\rangle/s$. Inside the disc the maximum is $\alpha|\lambda|-\beta\langle\lambda,v\rangle$, attained at $w=\alpha\hat\lambda-\beta v$. At the speed limit, $\mathcal W(v)$ is the part of the disc $\ballc(-\beta v,\alpha)$ where $\langle w,v\rangle\le0$, because the projection of the outer cap onto the line $\langle w,v\rangle=0$ falls inside the chord. The same maximum is attained there, because the optimal push points into $K$. It is tangent on a slide, and it points inwards when an interior arc leaves the speed limit (Step 2 of the proof of Theorem~\ref{thm:synthesis} in Appendix~\ref{app:proof61}). Hence the minimum is $-(\langle e^*,v\rangle+\alpha|\lambda(0)|-\beta\langle\lambda(0),v\rangle)/s=-H/s=-1$.
\end{proof}

As in the classical link between the maximum principle and the Hamilton--Jacobi equation, the price of velocity is $-s$ times the velocity gradient of the minimum time. For the player, the equation says that, whatever he does, the time he still needs falls by at most one second every second. At the kinks of $T$, where several directions maximize, the inequalities of~\cite{ColomboPalladino2016} remain to be checked. The formula is computable in dimension four, so it gives an example for the general theory beyond those of~\cite[Section~8]{ColomboPalladino2016}, a moving interval and a planar set with a hole.

\begin{remark}[Capture in finite time]\label{rem:capture}
Along a fastest motion, the time still needed decreases at rate one. Indeed, let $x(\cdot)$ be optimal from $x_0$. Then $T(x(\tau))=T(x_0)-\tau$ for $0\le\tau\le T(x_0)$, since the rest of an optimal motion is admissible and a faster motion from $x(\tau)$ would give a faster one from $x_0$. So the minimum time, computed here from the reach sets, is a Lyapunov function for capture in finite time.
\end{remark}

\begin{remark}[Interception after top speed]\label{rem:zhao}
At the first touch, only the motion that goes furthest along $e^*$ reaches the touch point (Theorem~\ref{thm:touch}(c)). The same holds at the minimum time $T$ to a far fixed point $X$, with $r=0$ and $e^*$ as in Theorem~\ref{thm:mintime}(a). Indeed, Theorem~\ref{thm:mintime}(a) and~\eqref{eq:lag} give $\langle X-c_0,e^*\rangle=J(v_0,e^*,T-\delta)$. So a motion that reaches $X$ at the time $T$ goes furthest along $e^*$, and this motion is unique (Theorem~\ref{thm:synthesis}). Consider now an exact capture, at a time $T>t_r$, of a target that moves along a known path. The capture point lies on the boundary of the reach, and the fastest capture goes furthest along every outer normal $e^*$ of the reach at this point. Such a normal need not be unique, since the reach can have corners. For instance, for a runner at top speed the same slide is optimal for a range of directions (Corollary~\ref{cor:front}). Let $s<V$, and suppose that the constant push $\alpha e^*$ from $v_0$ reaches top speed before the time $T$, that is, $T-\delta>T_{\rm free}$. Then this motion is a turning motion with a junction (Theorem~\ref{thm:allhorizons}(a)), and if $v_0$ is not on the line of $e^*$, its slide has positive length. Indeed, a slide of zero length would give $\lambda_J=0$, and the interior arc would be the constant push $\alpha e^*$, by~\eqref{eq:arcprice}. If the motion ended at the junction, it would be this push, which keeps the velocity in $K$ only up to $T_{\rm free}<T-\delta$. Otherwise it would run straight from $se^*$, which this push reaches only from a velocity on the line of $e^*$. In~\cite[Lemma~5]{Zhao2025}, the pursuer has no drag and captures in minimum time an evader running in a straight line, and once at top speed it keeps a constant velocity. For a target that moves along a known path, a constant velocity after top speed is therefore optimal only when the initial velocity is parallel to $e^*$. For instance, take a player without drag and without delay, with $s=8$~m/s and $\alpha=4$~m/s$^2$, running at $4$~m/s at a right angle to the direction of a fixed point $50$~m away. He reaches it in $7.354$~s at best, after a slide of $0.65$~s. The best constant push followed by a constant velocity takes $7.435$~s (Appendix~\ref{app:num}).
\end{remark}

%%%%%%%%%%%%%%%%%%%%%%%%%%%%%%%%%%%%%%%%%%%%%%%%%%%%%%%%%
\section{Who Reaches the Ball First}
\label{sec:football}

In this section we use the reach to compare two decisions after the ball is lost: pressing the carrier, or retreating into a compact block. Our team $A$ has just lost the ball at time $0$, and the opponent $B$ has it at the feet of the carrier. Each player has his own parameters $s_i$, $\alpha_i$, $\beta_i$, $\delta_i$, $r_i$. The pitch is $\Omega=[0,105]\times[0,68]$, and our goal is at the centre of the line $x=0$.

\subsection{The Race after a Pass}
\label{subsec:race}

Until the release, our players follow a \emph{policy} $P$: constant pushes towards chosen points, computed at time $0$ from the observed positions and kept unchanged when these positions carry errors. The carrier keeps his velocity with the ball at his feet. The \emph{pressure time} $T_{\rm press}(P)$ is the first time one of our players is within his reach radius of that ball. The carrier needs at least $t_{\min}$ to prepare a pass and waits at most $t_{\max}$, so the release time satisfies $t_{\min}\le t_r\le t_{\max}$ and $t_r<T_{\rm press}(P)$. If no such time exists, the press reaches him first. After the release the ball follows~\eqref{eq:ball}. Each of our players reacts after his delay, from his state at $t_r$. Each opponent starts from his state at time $0$ with no delay, as if he knew the pass in advance, which is the worst case for us. Our first touch is $T_A(\theta,\sigma)=\min_{i\in A}\min\{t\ge t_r:\ \dist(b(t),R_i(t))\le r_i\}$. An opponent $j$, other than the passer and onside at the release, completes the pass at a reception time $t$ if $\dist(b(t),R_j(t))\le r_j$, the ball is still on the pitch, and $t+\tau_m<T_A(\theta,\sigma)$. Here $\tau_m\ge0$ is a safety margin. Following Law~11~\cite{IFAB}, a receiver in our half who is nearer to our goal line than both the ball and the second-last of our players at the release is excluded. Our goalkeeper, who is not modelled, is taken as the last player, so the second-last is our last outfield player. The position of the receiver at the release is only known to lie in his reach, and the ball and our players carry errors. A reception is possible if the receiver can be onside, and certain only if he is onside for all these positions. Teammates who are not the receiver let the ball run.

A Lipschitz function $\psi$ on $\Omega$, with constant $L_\psi$, measures how dangerous a reception point is for us. The \emph{score} of a policy is the most dangerous completed pass:
\[
W(P)=\sup\bigl\{\psi(b(t)):\ t_r,\ (\theta,\sigma),\ j\ \text{and}\ t\ \text{as above}\bigr\}.
\]
Lower is better. With $\psi(z)=-|z-c_{\rm goal}|$, where $c_{\rm goal}$ is the centre of our goal, $-W(P)$ is the closest to our goal that the opponent can complete a pass.

\subsection{Certified Comparisons}
\label{subsec:certified}

Real data are uncertain. We assume the parameters of each player known, the initial positions known within $\varepsilon_p$, the initial velocities within $\varepsilon_v$, and the friction of the ball within $[\kappa_-,\kappa_+]$. Let $\varepsilon_i(t)$ be the resulting bound on the Hausdorff distance between the true and the nominal reach of player $i$. It is given by Proposition~\ref{prop:sens} and, for our players, whose state at the release comes from the first phase, by Theorem~\ref{thm:motion}(c). Let $\varepsilon_b(t)$ be the same bound for the ball, including the error on the release point.

The tests below use the signed distance from a point $y$ to a compact convex set $C$ with support function $h_C$, $\sd(y,C)=\max_{|e|=1}(\langle y,e\rangle-h_C(e))$. Outside $C$ it is the distance, and inside $C$ it is not positive, so $\dist(y,C)=\max\{0,\sd(y,C)\}$, as in the proof of Theorem~\ref{thm:mintime}(b). In particular, for $r>0$, $\dist(y,C)\le r$ exactly when $\sd(y,C)\le r$. Like the distance, $\sd$ is $1$-Lipschitz in $y$, and in $C$ for the Hausdorff distance, since $|h_C(e)-h_{C'}(e)|\le\dH(C,C')$ for every unit vector $e$.

\begin{definition}[Possible and certain touches]\label{def:certain}
Let $d_i^-(t)\le\sd\bigl(b(t),R_i(t)\bigr)\le d_i^+(t)$ be bounds computed from the nominal data. Player $i$ \emph{possibly} touches at time $t$ if $d_i^-(t)\le r_i+\varepsilon_i(t)+\varepsilon_b(t)$, and \emph{certainly} touches if $d_i^+(t)\le r_i-\varepsilon_i(t)-\varepsilon_b(t)$.
\end{definition}

The two discs of Theorem~\ref{thm:reach} give $d_i^-=|b-c_i|-V_i\rho_i$ and $d_i^+=|b-c_i|-\rho_i^{\rm in}$, where $\rho_i^{\rm in}=V_i\rho_i$ inside the window and $\rho_i^{\rm in}=\tilde s_i\rho_i$ after it. Indeed, the signed distance from $y$ to $\ballc(c,\rho)$ is $|y-c|-\rho$, and it decreases when the set grows. Proposition~\ref{prop:sharp} below gives much sharper bounds.

Write $T_A^{\rm early}$ and $T_A^{\rm sure}$ for our first possible and first certain touches. Similarly, $T_{\rm press}^{\rm early}$ and $T_{\rm press}^{\rm sure}$ are the first times at which the nominal distance between one of our players and the ball of the carrier falls below $r+\varepsilon$ and below $r-\varepsilon$. Here $r$ is the reach radius of this player, and $\varepsilon$ is the sum of his position error and that of the carrier. A reception $(j,t)$ is \emph{possible} if $j$ possibly touches at $t$, $j$ can be onside at the release, the ball can still be on the pitch, and $t+\tau_m<T_A^{\rm sure}$. It is \emph{certain} if $j$ certainly touches at $t$, every point he can occupy at the release is onside, the ball is surely on the pitch, and $t+\tau_m<T_A^{\rm early}$. Define
\begin{align*}
W^+(P)&=\sup\bigl\{\psi(b(t))+L_\psi\varepsilon_b(t):\ t_{\min}\le t_r\le t_{\max},\ t_r<T_{\rm press}^{\rm sure},\ (j,t)\text{ possible}\bigr\},\\
W^-(P)&=\sup\bigl\{\psi(b(t))-L_\psi\varepsilon_b(t):\ t_{\min}\le t_r\le t_{\max},\ t_r<T_{\rm press}^{\rm early},\ (j,t)\text{ certain}\bigr\}.
\end{align*}

\begin{theorem}[Certified comparison]\label{thm:certcomp}
For every situation compatible with the data, $W^-(P)\le W(P)\le W^+(P)$. Consequently, if $W^+(\text{press})<W^-(\text{retreat})$, pressing is better in every such situation, and symmetrically for retreating; otherwise the comparison is unresolved.
\end{theorem}

\begin{proof}
The true reach of each player is within Hausdorff distance $\varepsilon_i$ of the nominal one, and the true ball within $\varepsilon_b$ of the nominal one. The true signed distance between ball and reach is thus within $\varepsilon_i+\varepsilon_b$ of the nominal one, which lies between $d_i^-$ and $d_i^+$. Since $r_i>0$, a touch means that this signed distance is at most $r_i$. Hence a true touch is a possible touch and a certain touch is a true touch. In particular, $T_A^{\rm early}\le T_A\le T_A^{\rm sure}$ and $T_{\rm press}^{\rm early}\le T_{\rm press}\le T_{\rm press}^{\rm sure}$. The same inclusions decide the onside status and whether the ball is in play. Therefore every certain reception with $t_r<T_{\rm press}^{\rm early}$ is a true completed pass, and every true completed pass is a possible reception with $t_r<T_{\rm press}^{\rm sure}$. Comparing the values, with $|\psi(b_{\rm true})-\psi(b)|\le L_\psi\varepsilon_b$, gives the two inequalities, and the consequence follows from $W(\text{press})\le W^+(\text{press})<W^-(\text{retreat})\le W(\text{retreat})$.
\end{proof}

After the window the two discs are $(V-\tilde s)\rho$ apart, about $4$~m after four seconds for the example player, and this is too loose for long passes. The following bounds are almost as cheap.

\begin{proposition}[Sharper bounds]\label{prop:sharp}
Let $t\ge\delta$, $\tau=t-\delta$ and $c_\delta=p_0+\delta v_0$. For a unit vector $e$ put $y=\langle e,v_0\rangle$ and $Y(q)=V-(V-y)e^{-\beta q}$, with $Y(q)=y+\alpha q$ if $\beta=0$.
\begin{enumerate}[label=(\alph*)]
\item For every unit vector $e$,
\[
h_{R(t)}(e)\le\langle c_\delta,e\rangle+\int_0^\tau\min\bigl\{Y(q),\,s\bigr\}\,dq,
\]
with equality when $v_0=0$ or $e=v_0/|v_0|$. Consequently, for every point $b$, $\langle b-c_\delta,e\rangle-\int_0^\tau\min\{Y(q),s\}\,dq$ is a lower bound for $\sd(b,R(t))$, and so for $\dist(b,R(t))$.
\item Let $s<V$. For a unit vector $e$, consider the motion that pushes $\alpha e$ until it reaches top speed, then turns its velocity towards $se$ along the circle $|v|=s$ with the push $\beta s\,\nu(\theta)\pm a_\perp\hat t(\theta)$, the sign chosen to turn the shorter way, and then pushes $\beta se$. Its position at time $t$ lies in $R(t)$, and so does the convex hull of these positions and of the inner disc of Theorem~\ref{thm:reach} (of the outer disc inside the window).
\end{enumerate}
If $s\ge V$, the reach is the outer disc at every time by Theorem~\ref{thm:reach}(c), and the bound in (a) is that disc.
\end{proposition}

\begin{proof}
(a) Since $|v|\le s$, $R(t)\subset R(t_1)+\ballc\bigl(0,s(t-t_1)\bigr)$ for every $t_1\in[\delta,t]$. The outer disc of Theorem~\ref{thm:reach} contains $R(t_1)$, and its support function in the direction $e$ is $\langle c_\delta,e\rangle+\int_0^{\tau_1}Y$, where $\tau_1=t_1-\delta$. The resulting bound $\int_0^{\tau_1}Y+s(\tau-\tau_1)$ has derivative $Y(\tau_1)-s$ with respect to $\tau_1$, and $Y$ is nondecreasing because $y\le\tilde s\le V$, so its minimum over $\tau_1\in[0,\tau]$ is $\int_0^\tau\min\{Y,s\}$. If $v_0=0$ or $e=v_0/|v_0|$, the push $\alpha e$ keeps the velocity equal to $Ye$ until $Y$ reaches $s$, if it does, and the push $\beta se$ then keeps it at $se$. This motion attains the bound. Finally, $\sd(b,R(t))\ge\langle b,e\rangle-h_{R(t)}(e)$ by definition, and $\dist\ge\sd$.

(b) The three pushes have norms $\alpha$, $(\beta^2s^2+a_\perp^2)^{1/2}=\alpha$ and $\beta s<\alpha$. During the turn $u-\beta v=\pm a_\perp\hat t$ is tangent to the circle, so the velocity turns at the rate $\omega$ with no reaction and solves~\eqref{eq:law}. Afterwards it stays at $se$. The reach is convex by Theorem~\ref{thm:reach}(d).
\end{proof}

Everything in Proposition~\ref{prop:sharp} is explicit. Top speed is reached at the root of a quadratic equation in $z=e^{-\beta q}$ (in $q$ if $\beta=0$). The turn then lasts the angle between the velocity at that moment and $e$, divided by $\omega$. Part (a) is the outer disc corrected for the speed limit, and part (b) replaces the constant velocities behind the inner disc by motions that use the full push. For the example player, the bound (a) exceeds the support function by at most $0.018$~m. The hull in (b) falls short of it by at most $0.005$~m (Appendix~\ref{app:num}).

\begin{remark}[Computing the bounds]\label{rem:compute}
The lower bound $W^-$ may be evaluated on any finite set of passes and reception times, since a certain reception there is a completed pass. The upper bound $W^+$ needs every pass. Appendix~\ref{app:num} computes instead, on finitely many cells of passes, a number $\widehat W(P)$ with $W(P)\le\widehat W(P)$ for every situation compatible with the data. So $\widehat W(\text{press})<W^-(\text{retreat})$ is enough to show that pressing is better, and symmetrically.
\end{remark}

\subsection{An Example}
\label{subsec:example}

The example is stylized: it illustrates the method, not a tactical rule. Our five players start at $(60,46)$, $(55,37)$, $(44,34)$, $(32,28)$ and $(32,40)$ with velocities $(-1,0)$, $(-1,1)$, $0$, $0$ and $0$~m/s. The carrier starts at $(63,45)$ with velocity $(-1,-0.5)$~m/s, with the ball at the offset $(-0.5,-0.5)$~m from him. The three other opponents start at $(53,30)$, $(68,35)$ and $(42,40)$, all with velocity $(-1,0)$~m/s except the first, at $(-2,0)$~m/s. All players have $s=8.5$~m/s, $\alpha=7$~m/s$^2$, $\beta=0.7$~s$^{-1}$ (so $V=10$~m/s and the cap binds) and $r=1$~m. Our reaction delay to the pass is $0.25$~s, and our players start their plan at the loss. The ball has $\kappa=0.35$~s$^{-1}$, passes have speeds from $4$ to $24$~m/s in all directions, $t_{\min}=0.5$~s, $t_{\max}=3$~s and $\tau_m=0$. Under pressing, our first player pushes towards the position of the ball at $0.7$~s. The second pushes towards the middle of the lane between the carrier and the opponent at $(53,30)$, and the third towards the point $2$~m on the goal side of that opponent. Under retreating, these three players push towards $(48,40)$, $(44,33)$ and $(38,30)$. The danger is $\psi(z)=-|z-c_{\rm goal}|$.

The first phase is in closed form. The velocity follows the drag law until top speed. It then turns along the circle, and the tangent of half the angle between the velocity and the push decreases exponentially. With exact data, pressing reaches the carrier between $0.833$ and $0.835$~s.

We computed the bound $\widehat W$ of Remark~\ref{rem:compute} on cells of $0.02$~s in release time, $1^\circ$ in direction and $0.25$~m/s in speed. These cells were bisected up to five times where the value was below a target. We bounded $W^-$ on the grid of passes released at $0.5,0.52,\dots$~s. Reception times were taken every $0.01$~s up to a flight of $6$~s, with a bound for the tail. Every test was decided with a margin of $10^{-5}$~m against rounding errors (Appendix~\ref{app:num}).

With the bounds of Proposition~\ref{prop:sharp}, the closest completed pass against the press lands between $33.00$ and $33.72$~m from our goal. Against the retreat it lands between $15.13$ and $16.27$~m: the opponent waits the full $3$~s and plays a long pass behind our block into the penalty area. Since $33.00>16.27$, the computed bounds favour pressing in this situation (Theorem~\ref{thm:certcomp}, Remark~\ref{rem:compute} and Figure~\ref{fig:example}). This conclusion is numerical: the margin against rounding errors is checked in Appendix~\ref{app:num}, not proved. The refinement is not needed: on the unrefined cells the bounds of Proposition~\ref{prop:sharp} already give $17.82$~m against the press. The two discs of Theorem~\ref{thm:reach} do not settle the comparison there, because on long passes they leave open whether our deepest players intercept.

With tracking errors $\varepsilon_p=0.25$~m and $\varepsilon_v=0.3$~m/s, and friction in $[0.30,0.40]$, the comparison is unresolved, even with the sharper bounds. The position errors of the presser and of the carrier add up to $0.94$~m when the press nominally arrives, almost the reach radius. So its arrival is not certain, and the window may stay open. In addition, the range of friction moves a pass of $24$~m/s by up to $3$~m after three seconds of flight. The opponent then possibly completes a pass within $5$~m of our goal.

Errors only enlarge the possible receptions and shrink the certain ones. So no certain reception against the retreat is closer than $15.13$~m, and $\widehat W(\text{press})\ge W^-(\text{retreat})$. Likewise, the certain reception at $16.27$~m against the retreat is still possible, while no certain reception against the press is closer than $33.00$~m, so $\widehat W(\text{retreat})\ge W^-(\text{press})$.

\begin{figure}[tbp]
\centering\includegraphics{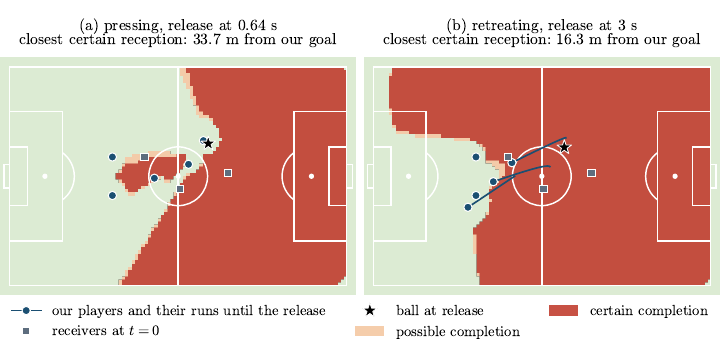}
\caption{Where the opponent can complete a pass, with exact data, at the release of the closest certain reception: (a) against the press, at $0.64$~s; (b) against the retreat, at $3$~s. Dark: a receiver certainly gets the ball first; light: possibly. Lines: the runs of our players until the release. Our goal is on the left. Bounds of Proposition~\ref{prop:sharp}, for passes every $1^\circ$ and $0.25$~m/s.}\label{fig:example}
\end{figure}

%%%%%%%%%%%%%%%%%%%%%%%%%%%%%%%%%%%%%%%%%%%%%%%%%%%%%%%%%
\section{Conclusion}
\label{sec:conclusion}

For a runner with a drag and a speed limit, maximal monotone operators and convex duality give the unique optimal motion in each direction at every horizon. They also give formulas that reduce to one-dimensional root finding and quadrature. On the stylized example of Section~\ref{sec:football}, with exact data, the computed bounds favour pressing the carrier over retreating.

Our results have four limits. Before the turn is complete, the optimal motion is known through the final angle of its slide, which is found numerically. The reach at these horizons therefore has no closed form. The push set is a disc, so a player who is stronger in some directions is not covered. The comparison of Section~\ref{sec:football} is lost under tracking errors of realistic size on the arrival of the press and on the friction of the ball. Finer computations would not restore it. Finally, the model has not been tested on tracking data.

\section*{Acknowledgements}
The authors used Claude (Anthropic, Claude Opus 5.5) to help edit the text and to check the numerical computations. Claude also helped to build the Python code that performs the computations. Every figure is drawn by this code from computed values. No figure, image or data was generated by an AI tool. The authors confirm the originality and accuracy of the content and take full responsibility for the paper.

\section*{Disclosure statement}
The authors report that there are no competing interests to declare.

\section*{Funding}
The authors received no funding for this work.

\section*{Data availability statement}
No data were collected or used in this study. The example of Section~\ref{sec:football} uses positions and velocities chosen for illustration, not tracking data. The Python code that computes every number and draws every figure of the paper is provided as supplementary material.

\appendix
%%%%%%%%%%%%%%%%%%%%%%%%%%%%%%%%%%%%%%%%%%%%%%%%%%%%%%%%%
\section{Proofs for Sections~\texorpdfstring{\ref{sec:synthesis}}{6} and~\texorpdfstring{\ref{sec:short}}{7}}
\label{app:proofs}

This appendix contains the proofs of Theorems~\ref{thm:synthesis} and~\ref{thm:allhorizons}, and those of Corollaries~\ref{cor:onlyif} and~\ref{cor:slidetime} and Proposition~\ref{prop:Tbar}, which use the same construction. We begin with the contact of the backward arcs with the speed limit.

\subsection{Backward Arcs and Their Contact with the Speed Limit}
\label{app:contact}

For $0\le\vartheta<\gamma$ and $\vartheta\le\chi<\pi/2$, let $\Gamma=\Gamma_{\chi,\vartheta}(q)$ be the velocity $q$ seconds before the junction on the interior arc with junction angle $\chi$ and final angle $\vartheta$, continued backwards for all $q\ge0$. With $'=d/dq$, the pair $(\Gamma,\lambda)$ solves the autonomous system
\begin{equation}\label{eq:backward}
\Gamma'=\beta\Gamma-\alpha\frac{\lambda}{|\lambda|},\qquad \lambda'=e-\beta\lambda,\qquad \Gamma(0)=s\nu(\chi),\quad \lambda(0)=\lambda_J(\chi,\vartheta),
\end{equation}
and Theorem~\ref{thm:turning}(c) gives it explicitly. By~\eqref{eq:arcprice}, $\lambda(q)=e^{-\beta q}\lambda_J(\chi,\vartheta)+A_\beta(q)e$. Since $\langle\lambda_J(\chi,\vartheta),e\rangle\ge0$, as in the proof of Theorem~\ref{thm:turning}(a), $\langle\lambda(q),e\rangle\ge A_\beta(q)>0$, so $\lambda\ne0$ for $q>0$. The computation in the proof of Theorem~\ref{thm:turning}(b), valid wherever $\lambda\ne0$, shows that the quantity $H$ is constant along $\Gamma$, also after $\Gamma$ leaves $K$. It equals its value $s\cos\vartheta$ at the junction. Put $F=\frac12(|\Gamma|^2-s^2)$ and $\hat\lambda=\lambda/|\lambda|$.

\begin{lemma}[Contact with the speed limit]\label{lem:contact}
Suppose that $\Gamma(q_0)=s\nu(\varphi)$ with $\vartheta<\varphi<\pi$, and that $\lambda(q_0)\ne0$ and $\hat\lambda(q_0)=\nu(\varphi-\gamma)$. Then $F(q_0)=F'(q_0)=0$, $|\lambda(q_0)|=\alpha s(\cos\vartheta-\cos\varphi)/a_\perp^2$, and
\begin{equation}\label{eq:contact2}
F''(q_0)=-\frac{\alpha s\sin^2\gamma}{|\lambda(q_0)|}\,M(\varphi,\vartheta).
\end{equation}
If moreover $M(\varphi,\vartheta)=0$, then
\begin{equation}\label{eq:contact3}
F'''(q_0)=-\frac{\alpha s\omega\sin^2\gamma}{|\lambda(q_0)|}\,\partial_\varphi M(\varphi,\vartheta)>0.
\end{equation}
In particular, if $\chi>\vartheta$, the backward arc enters the disc at the junction when $M(\chi,\vartheta)>0$, and leaves it at once when $M(\chi,\vartheta)=0$.
\end{lemma}

\begin{proof}
At $q_0$, $F=0$ since $|\Gamma|=s$, and $F'=\langle\Gamma,\beta\Gamma-\alpha\hat\lambda\rangle=\beta s^2-\alpha s\cos\gamma=0$. Moreover $\langle e,\Gamma\rangle=s\cos\varphi$ and $\langle\lambda,\Gamma\rangle=s|\lambda|\cos\gamma$. So $H=s\cos\vartheta$ gives $|\lambda|(\alpha-\beta s\cos\gamma)=s(\cos\vartheta-\cos\varphi)$, and $\alpha-\beta s\cos\gamma=a_\perp^2/\alpha$. Hence $\lambda(q_0)$ is the price at the angle $\varphi$ of the slide with final angle $\vartheta$ (Lemma~\ref{lem:slide}, whose identities hold for every angle). Let $(v_{\rm sl},\lambda_{\rm sl})$ be this slide in backward time, with $v_{\rm sl}(q)=s\nu(\varphi+\omega(q-q_0))$. It solves $v_{\rm sl}'=\beta v_{\rm sl}-\alpha\hat\lambda_{\rm sl}$ and $\lambda_{\rm sl}'=e-\beta\lambda_{\rm sl}-M\,v_{\rm sl}/s$, with $M=M(\varphi+\omega(q-q_0),\vartheta)$, and $|v_{\rm sl}|=s$. At $q_0$ the two pairs agree, so $\Gamma'=v_{\rm sl}'$ and $\lambda'-\lambda_{\rm sl}'=M(\varphi,\vartheta)\nu(\varphi)$. The derivative of $\lambda\mapsto\lambda/|\lambda|$ is $(I-\hat\lambda\hat\lambda^{\top})/|\lambda|$, and $\langle\hat\lambda,\nu(\varphi)\rangle=\cos\gamma$. Hence $\Gamma''-v_{\rm sl}''=-\alpha M(\varphi,\vartheta)(I-\hat\lambda\hat\lambda^{\top})\nu(\varphi)/|\lambda|$ at $q_0$. Since $|v_{\rm sl}|$ is constant, $F''(q_0)=\langle\Gamma,\Gamma''-v_{\rm sl}''\rangle$, which is~\eqref{eq:contact2}. If $M(\varphi,\vartheta)=0$, the second derivatives agree too, $\lambda''-\lambda_{\rm sl}''=\omega\,\partial_\varphi M(\varphi,\vartheta)\,\nu(\varphi)$, and the same computation gives~\eqref{eq:contact3}. Its sign holds because $M(\cdot,\vartheta)<0$ on $[\pi/2,\pi)$, so $\varphi<\pi/2$, where $\partial_\varphi M<0$ by Lemma~\ref{lem:slide}. Finally, at the junction $q_0=0$ and $\varphi=\chi$. If $\chi>\vartheta$, then $\lambda_J(\chi,\vartheta)$ is a positive multiple of $u^*(\chi)$, so $\hat\lambda(0)=\nu(\chi-\gamma)$, and the last statement follows from~\eqref{eq:contact2} and~\eqref{eq:contact3} by Taylor's formula.
\end{proof}

\subsection{Proof of Theorem~\texorpdfstring{\ref{thm:synthesis}}{6.1}}
\label{app:proof61}

\begin{proof}[Proof of Theorem~\ref{thm:synthesis}]
\emph{The backward family.} For $\chi\in[0,\varphi^*]$ let $\Gamma_\chi=\Gamma_{\chi,0}$ be the backward arc of Appendix~\ref{app:contact} with final angle $0$, so that $(\Gamma_\chi,\lambda)$ solves~\eqref{eq:backward} with $\lambda(0)=\lambda_J(\chi,0)$. Let $q_\chi=\sup\{q_0:\ |\Gamma_\chi|\le s\text{ on }[0,q_0]\}$ be its first exit time and $F_\chi=\frac12(|\Gamma_\chi|^2-s^2)$. We use four facts.

(F1) For $q>0$, $\lambda\ne0$ and its polar angle lies in $[\chi-\gamma,0]$. Indeed $\lambda_J(\chi,0)$ is a nonnegative multiple of $\nu(\chi-\gamma)$, $\lambda$ is a positive combination of it and of $e$, and $\chi\le\varphi^*<\gamma$ because $M(\gamma,0)=\sqrt{1+k^2}\,(k-\sqrt{1+k^2})<0$.

(F2) \emph{Contact formula.} If $F_\chi(q_1)=F_\chi'(q_1)=0$, $\Gamma_\chi(q_1)=s\nu(\varphi_1)$ with $0<\varphi_1<\pi$, and $\lambda/|\lambda|=\nu(\varphi_1-\gamma)$ at $q_1$, then
\[
F_\chi''(q_1)=-\frac{a_\perp^2\,M(\varphi_1,0)}{(1+k^2)(1-\cos\varphi_1)} .
\]
This is~\eqref{eq:contact2} with $\vartheta=0$, since $\sin^2\gamma=1/(1+k^2)$. At $q_1=0$ it shows that $\Gamma_\chi$ enters the disc when $0<\chi<\varphi^*$.

(F3) At $\chi=\varphi^*$, $M(\varphi^*,0)=0$, the second derivative vanishes, and~\eqref{eq:contact3} with $\vartheta=0$ and $\omega=a_\perp/s$ gives
\[
F_{\varphi^*}'''(0)=\frac{a_\perp^3}{s}\,\frac{k\cos\varphi^*+(k^2+2)\sin\varphi^*}{(1+k^2)(1-\cos\varphi^*)}>0 ,
\]
so $\Gamma_{\varphi^*}$ leaves the disc at once.

(F4) \emph{Certified motions.} For $0\le q_0\le q_\chi$, the turning motion from $\Gamma_\chi(q_0)$ with junction $\chi$ after the time $q_0$ is admissible and has $M(\chi,0)\ge0$, so by Theorem~\ref{thm:turning} it is the only optimal motion for every $t\ge q_0+\chi/\omega$. The same holds for the slides from $s\nu(\varphi)$ with $\varphi\le\varphi^*$ (Corollary~\ref{cor:front}) and for the constant pushes along the diameter of $K$ in the direction $e$ (the case $\chi=0$). Hence, for any common long horizon, \emph{two certified motions that start from the same velocity coincide}.

\emph{Step 1: the upper half.} For $\chi\in(0,\varphi^*)$ and $0<q\le q_\chi$, the second coordinate of $\Gamma_\chi(q)$ is positive. It is positive for small $q>0$, since $\Gamma_\chi(0)=s\nu(\chi)$ with $\chi>0$. Otherwise, at the first $q$ where it vanishes, $\Gamma_\chi(q)=\varrho e$ with $|\varrho|\le s$. Then two different certified motions would start from $\varrho e$: the push along the diameter, and the motion along $\Gamma_\chi$, which leaves the diameter.

\emph{Step 2: exits are transversal and beyond $\varphi^*$.} Let $\chi\in(0,\varphi^*)$. Then $q_\chi>0$ by (F2). Also $q_\chi<\infty$: as $q\to\infty$, $\lambda/|\lambda|\to e$, so inside the disc $\langle e,\Gamma'\rangle\le\beta s-\alpha\langle e,\lambda/|\lambda|\rangle$ eventually stays below $(\beta s-\alpha)/2<0$. Suppose that $|\Gamma_\chi(q_1)|=s$ and $F'_\chi(q_1)=0$ for some $q_1\in(0,q_\chi]$, at an angle $\varphi_1\in(0,\pi)$ (Step 1). Tangency means $\langle\Gamma,\beta\Gamma-\alpha\lambda/|\lambda|\rangle=0$, so $\lambda/|\lambda|=\nu(\varphi_1\pm\gamma)$. By (F1), the angle $\varphi_1+\gamma$ is excluded, so (F2) applies. If $\varphi_1\le\varphi^*$, the slide from $s\nu(\varphi_1)$ and the motion along $\Gamma_\chi$ from $\Gamma_\chi(q_1)$ are two certified motions from the same velocity. They differ because $\Gamma_\chi$ is strictly inside the disc just before the junction. This contradicts (F4). If $\varphi_1>\varphi^*$, then $M(\varphi_1,0)<0$, by Lemma~\ref{lem:slide} when $\varphi_1\le\pi/2$, and because every term of $M$ is negative when $\pi/2<\varphi_1<\pi$. So $F_\chi''(q_1)>0$ and $F_\chi>0$ just before $q_1$, which contradicts $|\Gamma_\chi|\le s$ on $[0,q_1]$. Hence there is no tangential contact on $(0,q_\chi]$: $|\Gamma_\chi|<s$ on $(0,q_\chi)$, since an interior maximum of $F_\chi$ would be a tangential contact, and $F'_\chi(q_\chi)>0$. The exit angle $\Phi(\chi)$ of $\Gamma_\chi(q_\chi)$ lies in $(0,\pi)$ by Step 1, and $\Phi(\chi)\le\varphi^*$ would again give two different certified motions from the exit point. So $\Phi(\chi)\in(\varphi^*,\pi)$.

\emph{Step 3: continuity and the two ends.} All curves start on the circle, so continuity of the exit time needs a uniform start. Fix a compact interval $I\subset(0,\varphi^*)$. For $\chi\in I$, $M(\chi,0)$ is bounded below by a positive constant, so $F''_\chi(0)\le-c_I<0$ by (F2). Moreover, $|\lambda(q)|\ge\langle\lambda(q),e\rangle\ge e^{-\beta q}\langle\lambda_J(\chi,0),e\rangle$ is bounded below on $[0,1]$ uniformly in $\chi\in I$, so the right-hand side of~\eqref{eq:backward} is smooth there and $|F'''_\chi|\le C_I$ on $[0,1]$. Hence $F_\chi(q)\le-c_Iq^2/2+C_Iq^3/6\le-c_Iq^2/6<0$ for $0<q\le h_I=\min(1,2c_I/C_I)$ and every $\chi\in I$: no curve with $\chi\in I$ leaves the disc before $h_I$. For $\chi_0\in I$, the curve $\Gamma_{\chi_0}$ is strictly inside the disc on $[h_I,q_{\chi_0}-\xi]$ for every small $\xi>0$, with a margin, and it crosses the circle transversally at $q_{\chi_0}$ by Step 2. Since $\lambda_J(\chi,0)\neq0$ and $\lambda\neq0$ for $\chi\in(0,\varphi^*]$, the right-hand side of~\eqref{eq:backward} is smooth, and its solution depends smoothly on $\chi$, uniformly on $[0,q_{\chi_0}+1]$. So the implicit function theorem at the transversal crossing shows that $q_\chi\to q_{\chi_0}$ and $\Phi(\chi)\to\Phi(\chi_0)$ as $\chi\to\chi_0$. So $q_\chi$ and $\Phi$ are continuous on $(0,\varphi^*)$.

As $\chi\to\varphi^*$, (F3) provides points of $\Gamma_{\varphi^*}$ outside the disc arbitrarily close to $q=0$, so $q_\chi\to0$ and $\Phi(\chi)\to\varphi^*$. As $\chi\to0$, the junction price $\lambda_J(\chi,0)$ tends to $0$, so for each $q>0$ the direction $\lambda/|\lambda|$ tends to $e$, which is the direction for $\chi=0$. By the integral form of Theorem~\ref{thm:turning}(c) and dominated convergence, $\Gamma_\chi\to\Gamma_0$ uniformly on bounded intervals, although the right-hand side of~\eqref{eq:backward} is discontinuous at $q=0$ when $\chi=0$. The curve $\Gamma_0$ runs along the diameter, strictly inside on $(0,q_0)$, and crosses the circle transversally at $-se$ at $q_0=\frac1\beta\ln\frac{V+s}{V-s}$ ($q_0=2s/\alpha$ if $\beta=0$). An early exit near $se$ is excluded by $\Phi(\chi)>\varphi^*$, since $|\Gamma_\chi(q)-s\nu(\chi)|\le(\alpha+\beta s)q$. Hence $q_\chi\to q_0$ and $\Phi(\chi)\to\pi$.

\emph{Step 4: covering.} Let $Q=\{(\chi,q):\ 0\le\chi\le\varphi^*,\ 0\le q\le q_\chi\}$, with $q_{\varphi^*}=0$. By Step 3, $Q$ is a closed topological disc and $G(\chi,q)=\Gamma_\chi(q)$ is continuous on it. The map $G$ is injective. Indeed, if $G(\chi,q)=G(\chi',q')$, the two certified motions from that velocity coincide by (F4). In addition, $q$ and $\chi$ can be read from the motion as the first time after $0$ at which it is at top speed (or $0$ if it starts by sliding) and the angle at that time. Moreover, $G$ maps the side $\chi=0$ onto the diameter and the side $q=0$ onto the arc of angles $[0,\varphi^*]$. It maps the third side onto the arc $[\varphi^*,\pi]$, since $\Phi$ is continuous and injective with limits $\pi$ and $\varphi^*$. So $G(\partial Q)=\partial K^+$. By invariance of domain $G(\operatorname{int}Q)$ is open. Since $|\Gamma_\chi|\le s$ on $[0,q_\chi]$ and by Step 1, $G(Q)\subset K^+$. The set $G(\operatorname{int}Q)$ is connected, disjoint from $\partial K^+$ by injectivity, and meets $\operatorname{int}K^+$ by Steps 1 and 2, so it lies in $\operatorname{int}K^+$. It also equals $G(Q)\cap\operatorname{int}K^+$, which is closed in $\operatorname{int}K^+$ because $G(Q)$ is compact. Hence $G(\operatorname{int}Q)=\operatorname{int}K^+$, and $G$ is a homeomorphism from $Q$ onto $K^+$.

\emph{Step 5: conclusion.} Every $v_0\in K^+$ is $G(\chi,q)$ for exactly one $(\chi,q)\in Q$, and the corresponding turning motion, with $\tau_J=q$, is the one in the statement. Uniqueness among admissible turning motions with $\chi\le\varphi^*$ follows from (F4). Continuity in $v_0$ holds because $G$ is a homeomorphism, and continuity in $e$ by rotation. The value is Theorem~\ref{thm:turning}(a) with $\theta_{\rm end}=0$, rewritten as $s(t-\Delta)$. Finally $\bar T=\max_{0\le\chi\le\varphi^*}(q_\chi+\chi/\omega)$ is finite because $q_\chi$ is continuous on $[0,\varphi^*]$.
\end{proof}

\subsection{Proofs of Corollary~\texorpdfstring{\ref{cor:onlyif}}{6.2} and Proposition~\texorpdfstring{\ref{prop:Tbar}}{6.4}}
\label{app:proof62}

\begin{proof}[Proof of Corollary~\ref{cor:onlyif}]
By Step 4 of the proof of Theorem~\ref{thm:synthesis}, $s\nu(\varphi)$ is the exit point $G(\chi,q_\chi)$ of a curve with $0\le\chi<\varphi^*$ and $q_\chi>0$. By Theorem~\ref{thm:synthesis}, the corresponding motion is the only optimal one. It is strictly inside the disc on $(0,q_\chi)$.
\end{proof}

\begin{proof}[Proof of Proposition~\ref{prop:Tbar}]
By Theorem~\ref{thm:synthesis} and its proof, $T_{\rm turn}=\tau_J+\chi/\omega$ with $0\le\chi\le\varphi^*$ and $0\le\tau_J\le q_\chi$, the exit time of the backward curve $\Gamma_\chi$. The curve $\Gamma_0$ is the constant push backwards from $se$, so $q_0$ is its exit time, and $q_{\varphi^*}=0$. So it suffices to show that $q_\chi<q_0$ for $0<\chi<\varphi^*$. Put $\ell=|\lambda_J(\chi,0)|=\alpha s(1-\cos\chi)/a_\perp^2$ and $\zeta=\gamma-\chi$, so that $\lambda_J(\chi,0)=\ell\,\nu(-\zeta)$. By Theorem~\ref{thm:turning}(c),
\[
e^{-\beta q}\bigl(\Gamma_{\chi,1}(q)-\Gamma_{0,1}(q)\bigr)=-s(1-\cos\chi)+\alpha\int_0^{B(q)}\Bigl(1-\frac{b+\ell\cos\zeta}{\sqrt{(b+\ell\cos\zeta)^2+\ell^2\sin^2\zeta}}\Bigr)\frac{db}{(1+\beta b)^2}.
\]
The integrand is nonnegative, and $b-\sqrt{(b+\ell\cos\zeta)^2+\ell^2\sin^2\zeta}$ is a primitive of the bracket, so the integral is at most $\ell(1-\cos\zeta)$. Since $1-\cos\zeta\le1-\cos\gamma\le\sin^2\gamma=a_\perp^2/\alpha^2$, the right-hand side is at most $-s(1-\cos\chi)\bigl(1-\alpha^2(1-\cos\zeta)/a_\perp^2\bigr)\le0$. Hence $\Gamma_{\chi,1}\le\Gamma_{0,1}$. If $q_\chi\ge q_0$, then $\Gamma_\chi(q_0)\in K$ and $\Gamma_{\chi,1}(q_0)\le-s$, so $\Gamma_\chi(q_0)=-se$. This contradicts Step~1 of the proof of Theorem~\ref{thm:synthesis}, by which the second coordinate of $\Gamma_\chi$ is positive on $(0,q_\chi]$.
\end{proof}

\subsection{Proof of Theorem~\texorpdfstring{\ref{thm:allhorizons}}{7.2}}
\label{app:proof72}

\begin{proof}[Proof of Theorem~\ref{thm:allhorizons}]
By a reflection in the line of $e$, we take $e=(1,0)$ and $v_0\in K^+$, and we measure angles in $[0,\pi]$ from $e$. For $t\le T_{\rm free}$ the constant push is admissible, hence the only optimal motion by Theorem~\ref{thm:turning}(d). If $v_0$ is on the line of $e$, the constant push moves on this line and reaches $se$ at $T_{\rm free}$. For $t>T_{\rm free}$, the turning motion with $\chi=0$, this push followed by the straight run, is the only optimal motion by Theorem~\ref{thm:turning}(a), since $M(0,0)=1$. Assume from now on that the second coordinate of $v_0$ is positive. For $t\ge T_{\rm turn}$, Theorem~\ref{thm:synthesis} applies. We repeat the backward construction of its proof for every final angle.

\emph{Step 1: the threshold of a final angle.} Let $0\le\vartheta<\gamma$. The function $M(\cdot,\vartheta)$ decreases on $[0,\pi/2]$, $M(\vartheta,\vartheta)=\cos\vartheta-k\sin\vartheta>0$, and $M(\gamma,\vartheta)=(k^2+1)(\cos\gamma-\cos\vartheta)<0$, because $\tan\gamma=1/k$. Let $\varphi^*(\vartheta)\in(\vartheta,\gamma)$ be its zero. It depends continuously on $\vartheta$, $\varphi^*(0)=\varphi^*$, and $\varphi^*(\vartheta)\to\gamma$ as $\vartheta\to\gamma$.

\emph{Step 2: slides that end at the same angle end at the same time.} Let $0\le\vartheta<\gamma$, and consider two turning motions from the same initial velocity $w\in K$, with admissible interior arcs and $M(\chi_i,\vartheta)\ge0$. We stop them at the end of their slide, that is, at the horizons $t_i=\tau_{J,i}+(\chi_i-\vartheta)/\omega$, where they reach $s\nu(\vartheta)$. Let $t_1\le t_2$, where $t_1=0$ is allowed and means $w=s\nu(\vartheta)$. For $\vartheta>0$ every turning motion with the final angle $\vartheta$ is of this kind. For $\vartheta=0$ the condition matters: a slide to $se$ followed by the straight run ends at $se$ at every later horizon. We claim that $t_1=t_2$, so that the two motions coincide by Theorem~\ref{thm:turning}(a). Along each of them, $\langle e,v\rangle<s\cos\vartheta$ before the end. On the slide this holds because the angle decreases to $\vartheta$. On an interior arc with $\chi>\vartheta$, the price~\eqref{eq:arcprice} is a positive combination of $e$ and of $\lambda_J$, a nonnegative multiple of $\nu(\chi-\gamma)$. So the push makes an angle at most $\gamma-\chi$ with $e$, and $\frac{d}{d\tau}\langle e,v\rangle\ge\alpha\cos(\gamma-\chi)-\beta s>0$, which gives $\langle e,v\rangle<s\cos\chi<s\cos\vartheta$. If $\chi=\vartheta$, the arc is the constant push and $\frac{d}{d\tau}\langle e,v\rangle\ge\alpha-\beta s>0$. Now extend the first motion beyond $t_1$ by keeping the velocity $s\nu(\vartheta)$, with the push $\beta s\nu(\vartheta)$, which is admissible since $\beta s<\alpha$. This gives $J(w,e,t_2)\ge J(w,e,t_1)+(t_2-t_1)s\cos\vartheta$. The second motion earns at most $J(w,e,t_1)$ on $[0,t_1]$ and, if $t_1<t_2$, strictly less than $(t_2-t_1)s\cos\vartheta$ on $[t_1,t_2]$. This contradicts its optimality, so $t_1=t_2$.

\emph{Step 3: backward arcs and their contact with the speed limit.} For $\vartheta\le\chi\le\varphi^*(\vartheta)$, let $\Gamma=\Gamma_{\chi,\vartheta}$ be the backward arc of Appendix~\ref{app:contact}, and $F=\frac12(|\Gamma|^2-s^2)$. If $\chi=\vartheta$, then $\lambda_J=0$, the push is $\alpha e$, and $\Gamma$ moves away from $Ve$ on the line through $Ve$ and $s\nu(\vartheta)$ (on the horizontal line through $s\nu(\vartheta)$ if $\beta=0$). We call the part of this line inside $K$ the \emph{chord} of $\vartheta$. Since $\langle\lambda_J,e\rangle\ge0$, the direction $\lambda/|\lambda|$ depends continuously on $(\vartheta,\chi)$ for every $q>0$, and by dominated convergence $\Gamma$ depends continuously on $(\vartheta,\chi,q)$. By Lemma~\ref{lem:contact}, for $\vartheta<\chi<\varphi^*(\vartheta)$ the backward arc enters the disc at the junction, and for $\chi=\varphi^*(\vartheta)$ it leaves it at once.

\emph{Step 4: exits.} For $\vartheta<\chi<\varphi^*(\vartheta)$, let $q_\chi=\sup\{q:\ \Gamma([0,q])\subset K\}$, which is positive by Step~3. It is bounded uniformly: $|\lambda_J|$ is bounded and $\hat\lambda\to e$ as $q\to\infty$, uniformly in $(\vartheta,\chi)$, so there is $\bar q$ such that $\Gamma_1'\le-(\alpha-\beta s)/2$ for $q\ge\bar q$ while $\Gamma\in K$, and then $q_\chi\le\bar q+4s/(\alpha-\beta s)$. On $(0,q_\chi]$, $\Gamma_1'<0$ and the second coordinate of $\Gamma$ is positive, as in Step~1 of the proof of Theorem~\ref{thm:synthesis}. Hence every contact with the circle is at an angle $\varphi\in(\chi,\pi)$. We show that no contact on $(0,q_\chi]$ is tangential. At a tangential contact $q_0\in(0,q_\chi]$, $F'(q_0)=0$ gives $\langle\nu(\varphi),\hat\lambda\rangle=\cos\gamma$. The angle of $\hat\lambda$ lies in $[\chi-\gamma,0]$, and the other solution $\nu(\varphi+\gamma)$ is excluded because $\varphi+\gamma\in(\gamma,\pi+\gamma)$ and $2\gamma\le\pi$. So $\hat\lambda=\nu(\varphi-\gamma)$, which gives $\varphi\le\gamma$, and Step~3 applies. If $\varphi\le\varphi^*(\vartheta)$, consider the slide from $s\nu(\varphi)$ to $s\nu(\vartheta)$, and the motion from $s\nu(\varphi)$ that follows $\Gamma$ forwards to the junction and then slides to $\vartheta$. Both are turning motions with admissible interior arcs and nonnegative $M$, stopped at the end of their slide at $s\nu(\vartheta)$. By Step~2, applied from the initial velocity $s\nu(\varphi)$, they coincide. This is impossible, since the second one is strictly inside $K$ just before the junction, by Step~3, while the slide stays at top speed. If $\varphi>\varphi^*(\vartheta)$, then $M(\varphi,\vartheta)<0$, and Lemma~\ref{lem:contact} gives $F''(q_0)>0$, which is impossible since $F\le0$ on $[0,q_0]$ and $F(q_0)=F'(q_0)=0$. So $\Gamma$ is strictly inside $K$ on $(0,q_\chi)$ and leaves it transversally at $q_\chi$, at an angle $\Phi(\chi)$. The same comparison at the exit point gives $\Phi(\chi)>\varphi^*(\vartheta)$.

As in Step~3 of the proof of Theorem~\ref{thm:synthesis}, $q_\chi$ and $\Phi(\chi)$ are continuous on $(\vartheta,\varphi^*(\vartheta))$. Indeed, on compact subintervals $|\lambda_J|$ is bounded below, $F''(0)$ is uniformly negative, and the exits are transversal. As $\chi\to\varphi^*(\vartheta)$,~\eqref{eq:contact3} and the continuity of $\Gamma$ give $q_\chi\to0$ and $\Phi(\chi)\to\varphi^*(\vartheta)$. As $\chi\to\vartheta$, $\Gamma$ tends to the chord. The chord enters $K$ transversally at $s\nu(\vartheta)$, because $\cos\vartheta>\cos\gamma=s/V$ ($\cos\vartheta>0$ if $\beta=0$), and leaves it transversally at its other end, at an angle $\varphi_c(\vartheta)>\gamma$. Since $\Phi(\chi)>\varphi^*(\vartheta)>\vartheta$ and $|\Gamma'|\le\alpha+\beta s$ in $K$, the exit times stay away from $0$, and every limit of them is the exit time of the chord. So $q_\chi$ and $\Phi(\chi)$ tend to the exit time of the chord and to $\varphi_c(\vartheta)$.

\emph{Step 5: covering for a fixed final angle.} Let $Q_\vartheta=\{(\chi,q):\ \vartheta\le\chi\le\varphi^*(\vartheta),\ 0\le q\le q_\chi\}$, where $q_\vartheta$ is the exit time of the chord and $q_{\varphi^*(\vartheta)}=0$. By Step~4 it is a closed topological disc. Put $G_\vartheta(\chi,q)=\Gamma_{\chi,\vartheta}(q)$. Each point of $Q_\vartheta$ gives a turning motion from $G_\vartheta(\chi,q)$, the interior arc followed by the slide to $\vartheta$, with an admissible interior arc and $M(\chi,\vartheta)\ge0$. Two points with the same image give the same motion, by Step~2. The motion determines the point. Indeed, its interior arc is strictly inside $K$ between its ends (Step~4, and the chord meets the circle only at its ends). So $q$ is the infimum of the times $\tau>0$ at which the motion is at top speed, and $s\nu(\chi)$ is its velocity at the time $q$. So $G_\vartheta$ is injective. It maps the side $q=0$ onto the arc of angles $[\vartheta,\varphi^*(\vartheta)]$ and the side $\chi=\vartheta$ onto the chord. It maps the side of exits onto the arc $[\varphi^*(\vartheta),\varphi_c(\vartheta)]$, since $\Phi$ is continuous and injective with the limits of Step~4. These three pieces bound the closed circular segment $P_\vartheta$ cut from $K$ by the chord, on the side of these arcs. The set $G_\vartheta(\operatorname{int}Q_\vartheta)$ is connected, open by invariance of domain, and disjoint from $\partial P_\vartheta$ by injectivity. It contains the points $G_\vartheta(\chi,q)$ with $\vartheta<\chi<\varphi^*(\vartheta)$ and small $q>0$, which lie in $P_\vartheta$ near the arc. So it lies in the interior of $P_\vartheta$, and it is closed there, since $G_\vartheta(Q_\vartheta)$ is compact and $G_\vartheta(\partial Q_\vartheta)=\partial P_\vartheta$. Hence it is the whole interior, and $G_\vartheta$ is a homeomorphism of $Q_\vartheta$ onto $P_\vartheta$, as in Step~4 of the proof of Theorem~\ref{thm:synthesis}. For $\vartheta=0$ the chord is the diameter and $P_0=K^+$.

\emph{Step 6: nested segments.} The line through $Ve$ and $s\nu(\vartheta)$ has the slope $-s\sin\vartheta/(V-s\cos\vartheta)$, and the derivative of $s\sin\vartheta/(V-s\cos\vartheta)$ is $s(V\cos\vartheta-s)/(V-s\cos\vartheta)^2>0$ for $\vartheta<\gamma$, since $V\cos\gamma=s$. Without drag the chord is horizontal at the height $s\sin\vartheta$. So the segments $P_\vartheta$ decrease as $\vartheta$ increases, from $P_0=K^+$ to the point $s\nu(\gamma)$, where the line is tangent to the circle. Since $v_0$ is not on the line of $e$, there is a unique $\vartheta_0\in(0,\gamma]$ such that $v_0\in P_\vartheta$ exactly when $\vartheta\le\vartheta_0$. Moreover, $v_0$ lies on the chord of $\vartheta_0$, since a point of the open arc of $P_{\vartheta_0}$ stays in $P_\vartheta$ for $\vartheta$ slightly larger. The constant push from $v_0$ moves towards $Ve$ on this chord, so it leaves $K$ at $s\nu(\vartheta_0)$ at the time $T_{\rm free}$.

\emph{Step 7: the horizon as a function of the final angle.} For $0\le\vartheta\le\vartheta_0$ with $\vartheta<\gamma$, let $(\chi(\vartheta),\tau_J(\vartheta))=G_\vartheta^{-1}(v_0)$, and let $t_\vartheta=\tau_J(\vartheta)+(\chi(\vartheta)-\vartheta)/\omega$ be the horizon at which the corresponding turning motion ends at $s\nu(\vartheta)$. If $\vartheta_0=\gamma$, then $v_0=s\nu(\gamma)$, and we put $t_\gamma=0$. By Theorem~\ref{thm:synthesis}, $t_0=T_{\rm turn}$. For $\vartheta=\vartheta_0$ the point $v_0$ lies on the chord, the motion is the constant push, and $t_{\vartheta_0}=T_{\rm free}$. The map $\vartheta\mapsto t_\vartheta$ is continuous. Indeed, along a sequence $\vartheta_n\to\vartheta$ the points $(\chi(\vartheta_n),\tau_J(\vartheta_n))$ are bounded by Step~4. The arc of every limit point stays in $K$ and ends at $v_0$, and the condition $M\ge0$ passes to the limit. By Step~5, the limit is therefore $G_\vartheta^{-1}(v_0)$. If $\vartheta=\gamma$, the limit arc is tangent to the circle at $s\nu(\gamma)$, so its duration is $0$. The map is also injective. Two final angles with the same horizon $t>0$ would give two optimal motions at this horizon, with different final velocities, against Theorem~\ref{thm:turning}(a). The horizon $0$ occurs only at $\vartheta_0$, when $v_0=s\nu(\vartheta_0)$. Finally $t_0>T_{\rm free}$. Otherwise the constant push would be optimal at the horizon $T_{\rm turn}$. However, its velocity at that time has the positive second coordinate $e^{-\beta T_{\rm turn}}(v_0)_2$, while the optimal motion of Theorem~\ref{thm:synthesis} ends at $se$. So $\vartheta\mapsto t_\vartheta$ is a decreasing homeomorphism of $[0,\vartheta_0]$ onto $[T_{\rm free},T_{\rm turn}]$. For $T_{\rm free}\le t\le T_{\rm turn}$, the turning motion with the final angle $\vartheta$ such that $t_\vartheta=t$ is admissible and has $M(\chi,\vartheta)\ge0$, so it is the only optimal motion. This proves (a) and (b).
\end{proof}

\subsection{Proof of Corollary~\texorpdfstring{\ref{cor:slidetime}}{7.3}}
\label{app:proof73}

\begin{proof}[Proof of Corollary~\ref{cor:slidetime}]
If $M(\varphi,\theta_t)\ge0$, then $\varphi<\pi/2$, since $\theta_t<\varphi$ gives $M(\varphi,\theta_t)<M(\varphi,\varphi)=\cos\varphi-k\sin\varphi$, and the slide is optimal by Corollary~\ref{cor:front}. Conversely, suppose that the slide is optimal at the horizon $t$. If $\varphi=\pi$, then $v_0$ is on the line of $e$. The only optimal motion is then the constant push along this line, followed by the straight run (proof of Theorem~\ref{thm:allhorizons}), and it is not the slide. So $\varphi<\pi$. If $\theta_t>0$, then $t>T_{\rm free}$. Indeed, for $t\le T_{\rm free}$ the only optimal motion is the constant push (Theorem~\ref{thm:allhorizons}(a)), and it is not the slide, whose push $u^*(\theta)=\alpha\nu(\theta-\gamma)$ equals $\alpha e$ only when $\theta=\gamma$. So, by Theorem~\ref{thm:allhorizons}(a), the slide is a turning motion with the final angle $\theta_t$, an admissible interior arc and $M(\chi,\theta_t)\ge0$. Its interior arc has length $0$, since the slide stays at top speed. Indeed, an admissible interior arc of positive length is strictly inside $K$ just before the junction (Steps~3 and~4 of the proof of Theorem~\ref{thm:allhorizons}). So $\chi=\varphi$, and $M(\varphi,\theta_t)\ge0$. If $\theta_t=0$, the slide ends at $se$ by the horizon $t$. A motion that is optimal at the horizon $t$ and ends at $se$ stays optimal when it is continued by the straight run. Indeed, it then earns $J(v_0,e,t)+sh$ at the horizon $t+h$, while every motion earns at most $J(v_0,e,t)$ on $[0,t]$ and at most $sh$ on $[t,t+h]$. So the slide is optimal for long horizons, and Corollary~\ref{cor:onlyif} gives $\varphi\le\varphi^*$, that is, $M(\varphi,0)\ge0$. The three cases follow, since $M(\varphi,\theta)$ increases with $\theta$. If $\varphi\le\varphi^*$, then $M(\varphi,\theta_t)\ge M(\varphi,0)\ge0$. If $\varphi^*<\varphi<\gamma$, then $M(\varphi,0)<0<M(\varphi,\varphi)$, and $M(\varphi,\theta)\ge0$ exactly when $\theta$ is at least the arccosine in the formula, which holds exactly when $t\le t_{\rm slide}(\varphi)$. If $\varphi\ge\gamma$, then $M(\varphi,\theta_t)\le M(\varphi,\varphi)\le0$, with equality only if $\varphi=\gamma$ and $t=0$.
\end{proof}

%%%%%%%%%%%%%%%%%%%%%%%%%%%%%%%%%%%%%%%%%%%%%%%%%%%%%%%%%
\section{Computations}
\label{app:num}

The Python code that computes every number and draws every figure of the paper is provided as supplementary material. All numerical values in Sections~\ref{sec:turning}--\ref{sec:mintime} were obtained in two independent ways. The first is a direct discretization of~\eqref{eq:J}. The velocity is sampled at $500$ to $800$ points, and the constraints $|v|\le s$ and $|\dot v+\beta v|\le\alpha$ are imposed with the trapezoidal rule. The resulting second-order cone program is solved with the interior-point solver Clarabel~\cite{GoulartChen2026} through CVXPY~\cite{DiamondBoyd2016}.

The second integrates the backward system~\eqref{eq:backward} by the eighth-order Runge--Kutta method of Dormand and Prince (code DOP853~\cite{HairerNorsettWanner1993}) at relative tolerance $10^{-12}$. It solves the two equations $v(0)=v_0$ for $(\chi,\tau_J)$ by Powell's hybrid method~\cite{Powell1970}. A solution is accepted only if the residual is below $10^{-9}$, $M(\chi,\theta_{\rm end})\ge0$, and the interior arc stays in $K$. Such a solution satisfies the conditions of Theorem~\ref{thm:turning} up to the residual of the shooting equations, so its optimality is checked, not proved. An interval Newton test near the solution would make it a proof.

We took three players: $s=8$, $\alpha=4$, $\beta=0$; $s=9$, $\alpha=6$, $\beta=0.5$; and $s=8.5$, $\alpha=7$, $\beta=0.7$. For each, 30 random initial velocities and horizons in $[0.2,5]$~s gave accepted solutions. Their values agree with the cone programs to within $2\times10^{-5}$~m, the discretization error of the latter. The $543$ directions of Figure~\ref{fig:exactreach} also gave accepted solutions. For Theorem~\ref{thm:allhorizons}(b), eight initial velocities of the example player, six random and two at top speed, gave accepted solutions of Proposition~\ref{prop:short}(c) at $36$ horizons between $T_{\rm free}$ and $T_{\rm turn}$. Their final angles decreased with the horizon, and their values agreed with the cone programs to within $3\times10^{-5}$~m. The closed form of Corollary~\ref{cor:chain}(c) agrees with the shooting to eight digits. The third derivative in (F3) was compared with a computer-algebra expansion of~\eqref{eq:backward} at 50 digits for $10^{-6}\le k\le10^4$. The code also checks the dual formula~\eqref{eq:dual} and the first integral of Theorem~\ref{thm:turning}(b). It checks the derivatives in Corollary~\ref{cor:rate}, Theorem~\ref{thm:touch}(c) and Proposition~\ref{prop:HJ} as well, all to within $3\times10^{-7}$. The minimum times of Theorem~\ref{thm:mintime}, for fixed points and for a rolling ball, agree with bisection on cone programs to four decimals. For Remark~\ref{rem:zhao}, the formula of Theorem~\ref{thm:mintime}(a) gives $7.3543$~s, which bisection on cone programs reproduces to four decimals. The best constant push followed by a constant velocity, found by root finding over the direction of the push, takes $7.4354$~s.

For the example of Section~\ref{sec:football}, we compared the closed form of the first phase with the catching-up algorithm, introduced by Moreau~\cite{Moreau1977} for sweeping processes. During this phase each push $u$ is constant. The version of~\cite{CaoSaoud2026} for the maximal monotone operator $\beta I+N_K$ and the perturbation $u$ is then $v_{n+1}=\proj_K\bigl((1-h\beta)v_n+hu\bigr)$, and its convergence as $h\to0$ is proved there. The closed form and the algorithm agree to $0.002$~m at $h=10^{-3}$~s and to $2\times10^{-5}$~m at $h=10^{-5}$~s. The two bounds of Proposition~\ref{prop:sharp} were compared with cone programs for the example player. We used the initial velocities $0$, $(-1,0)$, $(-2,0)$, $(4,1)$ and $(7.5,-2)$~m/s, the horizons $1$, $3$ and $5$~s, and twelve equally spaced directions. The bound (a) is never below the cone program, and exceeds it by $0.0009$~m on average and $0.018$~m at most. The hull in (b) never exceeds it by more than $3\times10^{-5}$~m, the accuracy of the cone programs. It falls short by $0.0002$~m on average and $0.0045$~m at most. Without drag the bound (a) is looser. For $s=8$~m/s, $\alpha=4$~m/s$^2$, $v_0=(7.5,-2)$~m/s, $e=(0,1)$ and $t=5$~s it gives $27.50$~m, while the exact support, computed from the turning motions, is $26.65$~m.

The bounds of Section~\ref{sec:football} use three parts of the hull in (b), with $180$ directions $e$. These are the segment between the two endpoints of (b) that bracket the ball in angle, the hulls of the inner disc with each of these endpoints, and the inner disc itself. They use (a) in the direction of the ball and after one Newton step in the angle. Each choice gives a valid bound and affects only the sharpness. The hull of the inner disc and an endpoint $p$ is used through the discs $\ballc\bigl((1-\mu)c+\mu p,(1-\mu)\rho^{\rm in}\bigr)$, $0\le\mu\le1$, with $\mu$ near the point of tangency.

The bound $\widehat W$ of Remark~\ref{rem:compute} is computed on finitely many cells of passes. Let the release time, the direction and the speed vary in a cell $C$ of half-widths $h_t$, $h_\theta$ and $h_\sigma$ around $(t_c,\theta_c,\sigma_c)$. In the bounds for $C$, $\sigma$ stands for its largest speed $\sigma_c+h_\sigma$. After a flight time $\tau$, the ball of a pass of $C$ is within $|v_{\rm car}|h_t+\sigma A_\kappa(\tau)h_\theta+A_\kappa(\tau)h_\sigma$ of the ball of the centre pass. Here $v_{\rm car}$ is the velocity of the carrier, and $A_\kappa$ is defined as $A_\beta$ in Section~\ref{sec:model}. At the same flight time, the reach of an opponent moves by at most $sh_t$ (Theorem~\ref{thm:reach}(d)). The state of one of our players at the release moves by at most $sh_t$ in position and $(\alpha+\beta s)h_t$ in velocity, since $|\dot v|\le|u-\beta v|$. Proposition~\ref{prop:sens} turns this into a shift of his reach. The offside line at the release is set by the ball and by our last outfield player, and it moves by at most $sh_t$. The reach of a receiver at the release moves by at most $sh_t$ as well. A pass that none of our players certainly touches before a flight time $\tau_{\max}$ is received, if at all, within $(\sigma/\kappa)e^{-\kappa\tau_{\max}}$ of its position at $\tau_{\max}$. We add these amounts to $\varepsilon_b$ and $\varepsilon_i$ and evaluate the tests of Definition~\ref{def:certain} for the centre pass only. Receptions and our first touches are compared at the same flight time. Let $\widehat W(C)$ be the largest value $\psi(b(t))+L_\psi\varepsilon_b(t)$ over the possible receptions so obtained. Cells that contain no admissible pass are dropped, and $\widehat W(P)$ is the largest $\widehat W(C)$ over the other cells. Then $W(P)\le\widehat W(P)$. Indeed, at each flight time, the true ball and reaches of every pass of $C$ are within the enlarged errors of the nominal ones of the centre pass. So the proof of Theorem~\ref{thm:certcomp}, applied to the centre pass, shows that every completed pass of $C$ is a possible reception of the centre pass. This bounds $W$ directly, and not $W^+$, since the tests $d_i^\pm$ of the other passes of $C$ are never computed. They may differ from those of the centre pass by more than these amounts.

Reception times are sampled with a step $h$, and a sampled time $t_k$ stands for the interval $[t_k-h/2,t_k+h/2]$. In the possible touches we add $\sigma h/2$ to the ball and $sh/2$ to each reach, which covers this interval. Here $\sigma$ is the speed of the pass, and $\sigma_c+h_\sigma$ for a cell. For a cell, the ball is enlarged by $\sigma h/2$ in the test that it is on the pitch and in the value $\psi(b(t))+L_\psi\varepsilon_b(t)$ as well. A reception at $t_k$ counts as possible if $t_k-h/2+\tau_m$ is before the first sampled time at which one of our players certainly touches the ball. A reception in the same half step as our first certain touch is therefore counted, which can only enlarge $\widehat W$. A certain reception at $t_k$ counts only if $t_k+\tau_m$ is before our first sampled possible touch minus $h/2$, the earliest time that this touch covers. If none of our players possibly touches the ball at a sampled time up to $\tau_{\max}$, our first touch comes after $\tau_{\max}+h/2$, and a certain reception counts if $t_k+\tau_m<\tau_{\max}+h/2$.

The computation is carried out in double precision, without interval arithmetic. Every test is decided with a margin of $10^{-5}$~m in the direction that can only enlarge $\widehat W$ and shrink $W^-$. We evaluated the same bounds in 80-bit extended precision, with the same choices of directions, endpoints and tangency points. We took $400$ random initial velocities (a quarter of them at top speed) and $64$ horizons for each. They differ from the double-precision values by at most $3\times10^{-14}$~m, so the margin exceeds the rounding errors by about nine orders of magnitude. Interval arithmetic would turn this check into a proof.

\bibliographystyle{abbrv}
\bibliography{refs}

\end{document}